\documentclass[a4paper,10pt]{amsart}
\usepackage[plainpages=false]{hyperref}
\usepackage{amsfonts,mathrsfs,lscape}
\usepackage{verbatim}

\usepackage[T1]{fontenc}
\usepackage{lmodern,microtype,amsmath,amssymb,amsthm,booktabs,tabularx}
\usepackage{xcolor,fancyhdr}

\newtheorem{thm}{{Theorem}}[section]
\newtheorem{theorem}[thm]{Theorem}
\newtheorem{corollary}[thm]{{Corollary}}
\newtheorem{lemma}[thm]{{Lemma}}
\newtheorem{proposition}[thm]{{Proposition}}
\newtheorem{definition}[thm]{{\sc Definition}}

\newcommand{\Ran}{\operatorname{Ran}}
\newcommand{\C}{\mathbb C}
\newcommand{\R}{\mathbb R}
\newcommand{\Tr}{\operatorname{Tr}}
\newcommand{\ran}{\operatorname{ran}}
\newcommand{\one}{\mathbf 1}
\newcommand{\ev}{\operatorname{ev}}

\newcommand{\Hh}{\mathcal H}

\newcommand{\ip}[2]{\langle #1,#2\rangle}
\newcommand{\acal}{\mathcal A}
\newcommand{\V}{\mathcal V}
\newcommand{\W}{\mathcal W}
\newcommand{\E}{\mathcal E}
\newcommand{\Prob}{\mathbb P}
\newcommand{\Exp}{\mathbb E}
\newcommand{\iu}{\mathrm i}

\title[Uniformly bounded orthonormal bases]{Uniformly bounded orthonormal bases of holomorphic sections}
\author{Jingzhou Sun}

\address{Department of Mathematics, Shantou University, Shantou City, Guangdong
	515063, China} \email{jzsun@stu.edu.cn}
\thanks{The author is supported by the National Natural Science Foundation of China (Grant No. 12671106).}
\begin{document}


\begin{abstract}
Let $X$ be a compact complex projective manifold and let $L\to X$
be a holomorphic line bundle with a smooth Hermitian metric $h$ of
strictly positive curvature. Fix a smooth positive volume form $d\nu$ on $X$.
We prove that for every integer $p\ge1$, the space $H^0(X,L^p)$ admits
an orthonormal basis with respect to $h^p$ and $d\nu$ whose elements
have supremum norms bounded by a constant depending only on
$X,L,h$ and $d\nu$. This answers a question of Shiffman and gives a geometric solution to
Rudin's homogeneous basis problem in every dimension. The key is to
construct localized orthogonal blocks at successively larger scales.
At each stage, we reduce the norms of the evaluation maps on the remaining
subspace at the points of a finite mesh that controls the supremum norm.
At the same time, we retain enough local dimension to repeat the
construction. We then choose signs within each block and apply a
single Fourier transform to all the blocks and the final remainder.
\end{abstract}
\maketitle
\setcounter{tocdepth}{1}
\tableofcontents
\section{Introduction}
Write $\mathbb B_d$ for the unit ball in $\C^d$, with $d\ge2$,
and $S^{2d-1}=\partial\mathbb B_d$ for its boundary, equipped with normalized
surface measure. The Hardy space $H^2(\mathbb B_d)$, realized as the
closure of the holomorphic polynomials in the boundary space $L^2$, splits
orthogonally by homogeneous degree. Rudin's homogeneous basis problem asks for a bounded
orthonormal basis in each degree, with a single bound valid in every degree.
Allowing different degrees to mix changes the problem
\cite[Appendix~I]{Rudin1986Ball}.

Ryll and Wojtaszczyk \cite{RyllWojtaszczyk1983} constructed, in each degree, a
homogeneous polynomial whose boundary $L^2$ norm is
one and whose supremum is bounded independently of the degree.
Bourgain constructed complete bases for $d=2$ and subsequently for
$d=3$ \cite{Bourgain1985Ball,Bourgain2016Bases}. Two recent preprints,
by Gon\c calves, Ferreira and Radziwi\l\l{} \cite{GFR2026Sphere}
and by Wang, Zhang and Zhu \cite{WZZ2026Rudin}, give affirmative
answers in every fixed dimension.

A related question concerns the full space of real spherical harmonics
of a given degree on the unit sphere $S^d\subset\R^{d+1}$. He, Wang,
Zhang and Zhu \cite{HeWangZhangZhu2026Real} construct real orthonormal
bases with a bound independent of the degree for every $d\ge3$.
Dai and Ran \cite{DaiRan2026Real} obtain the single-degree result
for odd $d\ge3$. For even $d\ge2$, including $S^2$, they obtain a
uniform bound for a basis of the direct sum of the spaces of degrees
$N$ and $N+2$. In the holomorphic problem considered here, the basis
must lie in a prescribed space of sections at each degree.

\medskip

Let $\mathcal P_p(\C^d)$ denote the homogeneous holomorphic
polynomials of degree $p$. The Hopf map
$\pi:S^{2d-1}\to\mathbb{CP}^{d-1}$ sends a unit vector $z$ to
the complex line $[z]$ it spans. Write $d\sigma$ for normalized
surface measure and $d\nu_{\mathrm{FS}}=\pi_*d\sigma$ for its
pushforward, the normalized Fubini--Study volume form.
The hyperplane bundle $\mathcal O(1)$ has as its fiber over each point the dual of the corresponding
line. Restricting a polynomial to each line gives the canonical
linear isomorphism
\[
 \mathcal P_p(\C^d)\longrightarrow
 H^0(\mathbb{CP}^{d-1},\mathcal O(p)),\qquad F\longmapsto s_F,
 \qquad \mathcal O(p)=\mathcal O(1)^{\otimes p}.
\]
For the Fubini--Study metric $h_{\mathrm{FS}}$ on $\mathcal O(1)$,
the length of $s_F$ at $[z]$ is $|F(z)|/\|z\|^p$, where $\|z\|$
is the Euclidean norm of a nonzero representative. 
Consequently
\begin{align*}
 \sup_{[z]\in\mathbb{CP}^{d-1}} |s_F([z])|_{h_{\mathrm{FS}}^p}
 &=\sup_{z\in S^{2d-1}}|F(z)|,\\
 \int_{\mathbb{CP}^{d-1}} h_{\mathrm{FS}}^p(s_F,s_G)\,d\nu_{\mathrm{FS}}
 &=\int_{S^{2d-1}} F(z)\overline{G(z)}\,d\sigma(z).
\end{align*}

Shiffman \cite{Shiffman2015Sections} formulated the corresponding
question for positive line bundles as follows. Let $X$ be a connected compact complex projective manifold of complex
dimension $n\ge1$. Let $L\to X$ be an ample holomorphic line bundle
with a smooth Hermitian metric $h$ of strictly positive curvature, and
fix a smooth positive volume form $d\nu$ on $X$. For an integer $p\ge1$,
write $L^p=L^{\otimes p}$ for the tensor power, $h^p$ for its induced
metric, $\acal_p=H^0(X,L^p)$ for the space of global holomorphic sections,
and $N_p=\dim_{\C}\acal_p$. If $s,t\in\acal_p$, set
\[
 |s(x)|=h_x^p(s(x),s(x))^{1/2},\quad
 \ip{s}{t}_{\nu}=\int_X h_x^p(s(x),t(x))\,d\nu(x),\quad
 \|s\|_\infty=\sup_{x\in X}|s(x)|.
\]

How evenly can the mass of each section in an orthonormal basis be distributed? More precisely, can one choose an orthonormal basis in each
$\acal_p$ with a common supremum bound independent of $p$?
For $X=\mathbb{CP}^{d-1}$ and $L=\mathcal O(1)$ with the metric
and volume just specified, this question is equivalent to Rudin's
homogeneous basis problem.

Shiffman \cite{Shiffman2015Sections} constructed uniformly bounded
orthonormal systems of size at least $\beta_n N_p$ for an explicit
$\beta_n>0$. Marzo and Ortega-Cerd\`a
\cite[Theorem~2.1]{MarzoOrtega2015Sphere} obtained systems of at least
$(1-\varepsilon)N_p$ sections for each fixed $0<\varepsilon<1$. We prove that one can choose a full orthonormal basis.

\begin{theorem}\label{thm:main}
There is a constant $C=C(X,L,h,d\nu)$ such that for every $p\ge1$
the space $\acal_p$ admits an orthonormal basis
$(s_{p,k})_{k=1}^{N_p}$ satisfying
\[
\|s_{p,k}\|_\infty\le C
 \qquad (1\le k\le N_p).
\]
\end{theorem}

In particular, Theorem~\ref{thm:main} gives an alternative geometric
solution to Rudin's homogeneous basis problem in every fixed dimension.
The theorem also applies to other positive metrics and volume forms on the same
projective space, where the norm identities above need no longer hold.
The volume form is arbitrary
and need not be the volume form of the curvature metric.
The bound has the optimal order in $p$. Indeed, a unit section $s$
satisfies $1\le\nu(X)\|s\|_\infty^2$, where $\nu(X)=\int_Xd\nu$.

\medskip

We now consider the implications of this bound for the distribution of mass. 
For each basis element, let $d\lambda_{p,k}=|s_{p,k}|^2\,d\nu$.
This is a probability measure because $s_{p,k}$ has unit $L^2$ norm.

Choose a sequence of powers $p_\ell\to\infty$ and indices
$1\le k_\ell\le N_{p_\ell}$. Suppose the probability measures
$\lambda_{p_\ell,k_\ell}$ converge weakly to a measure $\lambda$
on $X$. Weak convergence means convergence of the integrals against
every continuous real-valued function on $X$. For each such function
$\psi\ge0$, the uniform bound gives
\[
 \int_X\psi\,d\lambda
 =\lim_{\ell\to\infty}\int_X\psi\,|s_{p_\ell,k_\ell}|^2\,d\nu
 \le C^2\int_X\psi\,d\nu .
\]
Thus, the measure $C^2\nu-\lambda$ is positive, since it integrates
every nonnegative continuous function to a nonnegative number.
Taking $\psi=1$ in the limit identity gives $\lambda(X)=1$.
Consequently \emph{every weak limit is absolutely continuous with
respect to $d\nu$, with the same upper bound on its density}.
Writing $f=d\lambda/d\nu$ for the Radon--Nikodym derivative, we have
\[
  d\lambda=f\,d\nu,\qquad 0\le f\le C^2\quad
  \nu\text{-almost everywhere},\qquad \int_X f\,d\nu=1 .
\]

For example, let $Y\subsetneq X$ be a proper complex subvariety.
Its smooth locus has positive real codimension, and its singular
locus has strictly smaller complex dimension. Applying the same
observation successively to the singular loci gives $\nu(Y)=0$,
since $d\nu$ is a smooth volume form. It follows that
\[
                         \lambda(Y)=0 .
\]
Thus the limiting measure has no atoms and assigns zero mass
to every divisor, including singular divisors.

For every sufficiently large $p$ we have $N_p>0$ by \eqref{rank}.
For any orthonormal basis $(w_a)_{a=1}^{N_p}$ with respect to $d\nu$,
the Bergman kernel function
\[
 B_p^\nu(x)=\sum_{a=1}^{N_p}|w_a(x)|^2
\]
is independent of the basis. In particular, the average of the mass
measures of the basis in Theorem~\ref{thm:main} is
\[
 \overline\lambda_p:=\frac1{N_p}\sum_{k=1}^{N_p}\lambda_{p,k}
 =\frac{B_p^\nu}{N_p}\,d\nu .
\]
Let $\omega$ be the positive curvature form of $(L,h)$, with the
normalization in Section~\ref{sec:scale}, and let
$d\nu_\omega=\omega^n/\int_X\omega^n$ be the corresponding
probability volume form. The Tian--Yau--Zelditch expansion in
Section~\ref{sec:kernels} gives
$p^{-n}B_p^\nu\,d\nu=(1+O(p^{-1}))\,\omega^n/n!$ uniformly on $X$.
Integrating gives $p^{-n}N_p\to\int_X\omega^n/n!>0$.
Dividing by $p^{-n}N_p$ yields
$\overline\lambda_p\rightharpoonup\nu_\omega$ as $p\to\infty$. Here
$\rightharpoonup$ denotes \emph{weak convergence of measures}.

A stronger question is whether the uniformly bounded bases can
be chosen so that, for every continuous $\psi:X\to\R$,
\[
 \lim_{p\to\infty}\max_{1\le k\le N_p}
 \left|\int_X\psi\,d\lambda_{p,k}-\int_X\psi\,d\nu_\omega\right|=0 .
\]
This would give uniform equidistribution across the basis.
Theorem~\ref{thm:main} gives the uniform density bound and leaves
this stronger question open for the bases constructed here.
For comparison, consider the result of Shiffman and Zelditch for random sections. In their setting, $d\nu=d\nu_\omega$. For each sufficiently
large $p$, choose $s_p$ independently from the unit sphere of
$\acal_p$ with its unitarily invariant probability measure.
By \cite[Theorem~5.1(b)]{sz1}, if $n\ge2$, then for almost every
such sequence one has
\[
                  |s_p|^2\,d\nu_\omega\rightharpoonup\nu_\omega
                  \qquad\text{as }p\to\infty .
\]

\medskip

To explain our approach, we first recall the methods used to solve Rudin's problem.
In two variables, the exponents of degree $p$ are indexed by the
integers $0,\ldots,p$. Bourgain multiplies the normalized monomials by
Rudin--Shapiro signs and takes a discrete Fourier transform
\cite{Bourgain1985Ball,Bourgain2016Bases}. Unitarity gives
orthogonality. The normalized monomials have a sharply varying size
profile at a given point, and cancellation on intervals of indices
controls the sum near its maximum. In three variables, the exponent
set is triangular. Bourgain rearranges a large part of this triangle
to admit rectangular Fourier sums, uses a quadratic phase to produce
cancellation, and incorporates the remaining directions by an
orthogonal mixing argument \cite{Bourgain2016Bases}.

The two higher-dimensional constructions handle the exponent simplex
in different ways. Gon\c calves, Ferreira and Radziwi\l\l{}
\cite{GFR2026Sphere} use a decomposition into pieces that can be
reassembled into a box for suitable degrees, a recursive reduction for
the other degrees, and estimates for quadratic sums over polytopes.
Wang, Zhang and Zhu \cite{WZZ2026Rudin} use minors of a discrete
Fourier matrix. The determinant identities give orthogonality, and
expanding the minors reduces the bound to estimates for rotations
of one polynomial with quadratic phases. Both constructions exploit
the coordinates and rotational symmetries of the sphere.

For ample line bundles, Shiffman \cite{Shiffman2015Sections} replaces monomials by normalized
peak sections centered at lattice-like configurations in coordinate
charts. The Gram matrix measures their departure from orthogonality.
Controlling its inverse square root allows him to orthonormalize the
sections while retaining a bound on the sum of their absolute
values. A finite Fourier transform then distributes their peaks over the resulting system. Marzo and Ortega-Cerd\`a
\cite{MarzoOrtega2015Sphere} start with Fekete configurations, which maximize the absolute value of an evaluation determinant. Choosing
the points at a slightly lower degree gives interpolation at the target degree. Decay estimates for matrices, via Jaffard's theorem, control the change of basis. The small difference between the two degrees accounts for the loss in dimension.

Following Shiffman, we separate localization from Fourier mixing. The main change is to select a small subspace in
each ball and to keep quantitative control of the orthogonal complement after all the balls have been processed. The complement is then available for another selection at a larger scale.

The construction uses two nested inductions. The outer index $j$ counts stages.
Initially, $\V_0=\acal_p$. At stage $j$ we cover $X$ by balls of radius
$R_j/\sqrt p$ in the curvature metric, with
$R_j=A^{(j+1)^2}$ for a fixed $A>1$. The inner index $i$ counts
centers at this scale. We hold $\V_j$ fixed while choosing the blocks
at these centers. Each block must capture part of the nearby
evaluation vectors and have small overlap with previously chosen
neighbors. A randomly chosen subspace of small relative dimension can meet both requirements.
We orthonormalize all the selected blocks together, denote their span by
$\W_j$, and only then pass to
\[
       \V_{j+1}=\V_j\cap\W_j^\perp,\qquad
       \V_j=\W_j\oplus\V_{j+1}.
\] The next stage uses new centers and new local spaces. If the procedure stops after $J_*$
steps, the orthogonal decomposition is
\begin{equation}
 \acal_p=\W_0\oplus\W_1\oplus\cdots\oplus\W_{J_*-1}\oplus\V_{J_*}.
 \label{overview}
\end{equation}

We need two estimates to hold simultaneously. Evaluation on the remainder
must decrease geometrically at the points of a finite mesh controlling
the supremum. Here a mesh is a finite set on which the maximum of
any section controls its maximum on $X$ up to a fixed factor.
At the same time, the remainder must retain enough
dimension in every ball at the next scale. Localization links these
requirements. A distant block uses very little of the mass in a test
ball. It also contributes very little to a Fourier sum evaluated
there. Exponential weights preserve this information through the
joint orthonormalization.

The last step explains the choice of scales. A block may contain on the order of
$R_j^{2n}$ columns. The sum of their individual lengths could be of order
$R_j^n$. We choose signs within each block so that the corresponding
polynomial on the unit circle is controlled at a cost of order
$\sqrt{\log(2R_j)}$ near its center. Here $\log$ is the natural
logarithm. After summation over the centers, the contribution of
stage $j$ in the scaled normalization of Section~\ref{sec:scale}
is at most
\[
             C\sqrt{\log(2R_j)}\,q^{j/4}
          \le C'(j+1)q^{j/4},\qquad 0<q<1,
\]
where $q$ is fixed independently of $p$. The series over $j$ converges.
When $R_j/\sqrt p$ first exceeds a fixed geometric threshold, we
include the entire remainder as a final block. The same sign estimate applies to this block with the entire mesh
in place of the points near one center.
In the scaled inner product, list the resulting orthonormal sections
as $u_0,\ldots,u_{N_p-1}$ with the sections in each block listed consecutively. Let
$\xi_a\in\{-1,1\}$ be the chosen signs and $z\in\C$ satisfy $|z|=1$.
Starting a block at index $b$ multiplies its local polynomial by
$z^b$, preserving its length. The summation just described controls
$\big|\sum_a\xi_a z^a u_a(x)\big|$ by a constant independent of $p$.
For $0\le k<N_p$ the final sections in the original normalization are
\[
 s_{p,k+1}(x)=\frac{p^{n/2}}{\sqrt{N_p}}
   \sum_{a=0}^{N_p-1}\xi_a e^{2\pi\iu ak/N_p}u_a(x).
\]
The signed Fourier matrix with normalization $N_p^{-1/2}$ is unitary.
The remaining factor $p^{n/2}$ restores the original inner product,
and $p^{n/2}/\sqrt{N_p}$ stays bounded for large $p$. This explains
why even a loss growing slowly with the total number of columns would
matter.

\textbf{Organization of the article.}
Section~\ref{sec-mesh} introduces the rescaled geometry, constructs
a mesh that controls the supremum norm and derives localization
estimates from Bergman kernel decay. Section~\ref{sec:choosing}
proves the Choosing Lemma, which balances the capture of prescribed
vectors against overlap with previously selected subspaces.
Section~\ref{layer} applies the lemma one ball at a time and bounds
the Gram matrix of the selected columns. Section~\ref{sec:induction}
orthonormalizes each layer and proves that the orthogonal complement
retains enough local dimension while its evaluation norms decrease
on the mesh. Section~\ref{assembly} chooses signs within each block
and completes the proof of Theorem~\ref{thm:main} with a single
Fourier transform across the entire basis.

\textbf{Declaration.} The author posed the problems, established the overall research direction, and bears sole responsibility for the content of this paper. In preparing this manuscript, the author made extensive use of ChatGPT as an interactive research aid to develop, refine, and draft mathematical arguments, explore alternative approaches, check calculations and examples, and polish the exposition. The author treated all AI-generated arguments and suggestions as unverified drafts, critically reviewed them, revised them where necessary, and independently verified them line by line before including them in the manuscript. 

\section*{Notation at a glance}\markboth{Notation at a glance}{Notation at a glance}
\begingroup
\renewcommand{\arraystretch}{1.42}
\noindent\begin{tabularx}{\linewidth}{@{}Xr@{\hspace{3em}}Xr@{}}
\toprule
\textit{Symbol} & \textit{Page} & \textit{Symbol} & \textit{Page}\\
\midrule
$r_{\mathrm{inj}},\,r$ & \pageref{idx:radius} & $\alpha_{\rm pr},\,\delta_{\rm pr},\,C_{\rm pr}$ & \pageref{idx:prob}\\
$b_-,\,b_+$ & \pageref{idx:radius} & $C_{\rm far},\,\rho_0$ & \pageref{idx:far}\\
$v_D,\,c_v,\,C_v$ & \pageref{idx:vol} & $C_0$ & \pageref{idx:capture}\\
$\rho_{\min},\,\rho_{\max}$ & \pageref{idx:density} & $\beta$ & \pageref{idx:beta}\\
$p_{\rm exp},\,c,\,C_{\rm exp}$ & \pageref{idx:exp} & $A$ & \pageref{idx:A}\\
$p_{\rm diag},\,C_{\rm diag}$ & \pageref{idx:diag} & $C_1,\,C_2$ & \pageref{e-32}\\
$p_0$ & \pageref{idx:pzero} & $C_3$ & \pageref{idx:three}\\
$c_0,\,M,\,C_{\rm B}$ & \pageref{e-berg} & $C_4$ & \pageref{e-c4}\\
$C_{\rm pack},\,K$ & \pageref{e-c-pack} & $C_{\rm near}$ & \pageref{e-c-near}\\
$\delta_0,\,\lambda,\,C_\phi$ & \pageref{idx:charts} & $C_\tau$ & \pageref{idx:tau}\\
$\delta,\,h_0$ & \pageref{idx:mesh} & $C_\beta$ & \pageref{idx:cbeta}\\
$C_{\rm row}$ & \pageref{idx:row} & $C_5$ & \pageref{idx:five}\\
$L_0$ & \pageref{e-L-0} & $C_6$ & \pageref{idx:six}\\
$W,\,C_{\rm tail}$ & \pageref{idx:tail} & $C_7$ & \pageref{idx:seven}\\
$c_1,\,c_\epsilon$ & \pageref{lem-choose} & $C_8,\,\gamma$ & \pageref{idx:eight}\\
$\epsilon,\,\theta,\,q$ & \pageref{idx:eps} & $C_{\rm sign}$ & \pageref{idx:sign}\\
$a,\,C_F$ & \pageref{idx:prob} & $C_A$ & \pageref{idx:final}\\
\bottomrule
\end{tabularx}
\endgroup

\bigskip
\section{Geometry, the Bergman kernel, the mesh, and localization}\label{sec-mesh}
\subsubsection*{Notation and conventions}

The letter $c$ denotes the fixed decay rate in Theorem~\ref{idx:exp}.
Subscripted constants retain their stated values. Generic positive
constants $C,C',C''$ may vary between estimates. Unless otherwise
specified, these bounds depend only on the geometry and previously
fixed parameters, independently of $p$, the layer, the center and the mesh point.

All Hilbert spaces are complex. For a bounded linear map $\mathsf{S}:E\to F$
between Hilbert spaces, its adjoint $\mathsf{S}^*:F\to E$ is characterized by
$\ip{\mathsf{S}u}{v}_F=\ip{u}{\mathsf{S}^*v}_E$ for $u\in E$, $v\in F$.

Write $\|\mathsf{S}\|=\sup_{\|u\|\le1}\|\mathsf{S}u\|$ for the operator norm, $\ran \mathsf{S}$
for its range and $I$ for the identity on the space under discussion.

On $\C^m$ the norm is the Euclidean one, with squared norm
$\sum_{\alpha=1}^m |u_\alpha|^2$. 

The notation $\mathsf{S}\le B$ for
self-adjoint operators on the same space means
$\ip{(B-\mathsf{S})u}{u}\ge0$ for every $u$. In particular, a positive operator
has a nonnegative quadratic form. For orthogonal projections this order
is equivalent to inclusion of ranges. Indeed, if $P\le Q$, then for
$v=Pv$ one has $\|v\|^2\le\|Qv\|^2\le\|v\|^2$, so
$\|(I-Q)v\|=0$. Conversely, range inclusion gives $QP=P$ and,
by taking adjoints, $PQ=P$. Thus $Q-P$ is an orthogonal projection and
has a nonnegative quadratic form.

\subsection{Geometric setting}\label{sec:scale}

Let $R^L$ be the curvature of the Chern connection of $(L,h)$.
In a local nonvanishing holomorphic frame $e$ with $|e|_h^2=e^{-\phi}$
the real-valued function $\phi$ is called the weight of the frame. We use
the convention $R^L=\partial\bar\partial\phi$.
Then $\omega=\iu R^L/(2\pi)$ is a K\"ahler form. With
$J_X$ the complex structure, write $g(v,w)=\omega(v,J_Xw)$ for its
Riemannian metric, $d_g$ for its distance, and $dv_g=\omega^n/n!$
for its volume.

\phantomsection\label{idx:radius}Let $r_{\text{inj}}$ be the injectivity radius of $(X,g)$. We fix a radius $r>0$ such that $20r<r_{\text{inj}}$. Let $\exp_x$ be the exponential map at $x\in X$. The tangent space $T_xX$ carries the Euclidean metric induced by $g$. Let $\nu_E$ denote the Euclidean volume form on $T_xX$. By compactness of $X$, there are uniform lower and upper bounds for the quotient $\frac{\exp_x^*\nu }{\nu_E}$ on the tangent ball bundle of radius $4r$. Let \[0<b_- \leq b_+<+\infty\] be the lower and upper bounds. 

\subsubsection*{The scaled metric and the spaces of sections}\label{scaled-volumes}
Since we work on $L^p$ for large $p$, it is convenient to rescale both the metric and the volume form. 
Define
\[
 \begin{gathered}
 H=\sqrt p,\qquad D=2n,\qquad d(x,y)=H d_g(x,y),\\
 d\mu=H^D d\nu,\qquad \Hh_p=L^2(X,L^p,h^p,d\mu).
 \end{gathered}
\]
The last space consists of square-integrable measurable sections,
identified when they agree almost everywhere. Write
$\ip{s}{t}=\int_X h^p_x(s(x),t(x))\,d\mu(x)$ and
$\|s\|_2^2=\ip{s}{s}$. The distance $d(x,y)$ depends on $p$, although we omit the index $p$ for simplicity.

Until the final normalization, we use this inner product throughout.
Since $H^D=p^n$ is constant on $X$, the rescaled and original inner
products determine the same orthogonal subspaces.
The induced norm changes by the factor $H^{D/2}$.


For $S>0$, put $B(x,S)=\{y\in X:d(x,y)<S\}$. 
Let $v_D$ denote the volume of the unit Euclidean ball. 
For $0<S\le4rH$, the unscaled radius is $S/H$, so
\[
 b_-v_DS^D=H^D b_-v_D(S/H)^D\le\mu(B(x,S))\le b_+v_DS^D .
\]
For $S>4rH$, we have
$\mu(B(x,S))\le H^D\nu(X)\le r^{-D}\nu(X)S^D$.
\phantomsection\label{idx:vol}Throughout the paper we use
\[
 c_v=b_-v_D,\qquad C_v=\max\{b_+v_D,r^{-D}\nu(X)\}.
\]
Thus $\mu(B(x,S))\le C_vS^D$ for every $S>0$, and
$\mu(B(x,S))\ge c_vS^D$ for $0<S\le4rH$.

We also have
\[\mu(B(x,S+\eta)\setminus B(x,S))\le C\eta S^{D-1}(0<\eta\le S\le 2rH)\]
Indeed, the radial integral is at most
$C\int_S^{S+\eta}u^{D-1}du\le C\eta(2S)^{D-1}$.

\subsection{A projection, its kernel and its evaluation row}\label{kernel}
$\acal_p$ embeds in $\Hh_p$ and is closed. Write $P_0:\Hh_p\to\Hh_p$ for the orthogonal projection
with range $\acal_p$. Let $P:\Hh_p\to\Hh_p$ be any orthogonal projection
with $P\le P_0$. We distinguish three uses of $P$.

\textbf{The operator.}
Choose an orthonormal basis $u_1,\ldots,u_m$ of $\ran P$, with
$m=\dim\ran P$. Orthogonality gives, for $s\in\Hh_p$,
\[
 P s=\sum_{\alpha=1}^m\ip{s}{u_\alpha}u_\alpha .
\]
Indeed, the right-hand side belongs to $\ran P$, and subtracting it from
$s$ leaves a vector orthogonal to every $u_\alpha$.
All sums in this subsection are zero for $m=0$.

\textbf{The integral kernel.}
For $w\in L_y^p$, let $w^*:L_y^p\to\C$ mean the functional
$\eta\mapsto h_y^p(\eta,w)$. For $x,y\in X$ define the fiber map
\[
 P(x,y)=\sum_{\alpha=1}^m u_\alpha(x)u_\alpha(y)^*
   \ \in\operatorname{Hom}_{\C}(L_y^p,L_x^p).
\]
Here $\operatorname{Hom}_{\C}$ denotes the space of complex linear
maps. Each summand sends $\eta\in L_y^p$ to
$h_y^p(\eta,u_\alpha(y))u_\alpha(x)$. Expanding the inner products
in the preceding formula gives
\begin{equation}
 (Ps)(x)=\sum_\alpha u_\alpha(x)
       \int_X h_y^p(s(y),u_\alpha(y))\,d\mu(y)
       =\int_X P(x,y)s(y)\,d\mu(y).
 \label{kerneldef}
\end{equation}
The integrals converge by Cauchy--Schwarz. The sum is finite, so
interchanging it with the integral is legitimate. This smooth kernel
is independent of the basis by unitary invariance of the sum.
In particular, $P_0(x,y)$ is the Bergman kernel for $d\mu$.
The symbol $|P(x,y)|$ means the operator norm between the two
Hermitian fibers. At $y=x$, every endomorphism of the complex line
$L_x^p$ is scalar multiplication. Identifying it with that scalar,
\[
                       P(x,x)=\sum_\alpha |u_\alpha(x)|^2\ge0 .
\]

\textbf{Evaluation after projection.}
The evaluation map $\ev_x:\acal_p\to L_x^p$ sends $u$ to $u(x)$.
Its composition with $P$, regarded here as mapping into $\acal_p$, is
\[
 \Hh_p\xrightarrow{\ P\ }\acal_p\xrightarrow{\ \ev_x\ }L_x^p,
 \qquad s\longmapsto Ps\longmapsto (Ps)(x).
\]
Direct evaluation on $\Hh_p$ would depend on the choice of
a representative of an equivalence class. The projected section has a unique holomorphic
representative, so the composition is well-defined.

Choose a unit vector $\eta_x\in L_x^p$. The unitary coordinate
$\eta_x^*:L_x^p\to\C$ sends $w$ to $h_x^p(w,\eta_x)$.
The scalar row $r_{P,x}=\eta_x^*\ev_xP:\Hh_p\to\C$ is bounded by
Cauchy--Schwarz in the finite expansion for $Ps$. Its adjoint
$r_{P,x}^*:\C\to\Hh_p$ sends $1$ to the vector
\begin{equation}
 v_x=\sum_\alpha \overline{\eta_x^*u_\alpha(x)}\,u_\alpha
      =P(\cdot,x)\eta_x\in\ran P .
 \label{vx}
\end{equation}
Indeed $\ip{s}{v_x}=r_{P,x}s$, by conjugate linearity in the second
variable. As the norm of this functional equals $\|v_x\|_2$
by Cauchy--Schwarz and testing $s=v_x/\|v_x\|_2$ when $v_x\ne0$,
\begin{equation}
 \|\ev_xP\|^2=\|r_{P,x}\|^2=\|v_x\|_2^2
        =\sum_\alpha|\eta_x^*u_\alpha(x)|^2=P(x,x).
 \label{rowid}
\end{equation}
Changing $\eta_x$ merely multiplies $v_x$ by a scalar of modulus
one. We suppress the choice in norms. If $\Pi\le P$ is another
orthogonal projection, $P\Pi=\Pi$ gives $r_{\Pi,x}=r_{P,x}\Pi$.
Taking adjoints in this identity gives
\begin{equation}
                 \Pi(x,x)=\|\Pi v_x\|_2^2\le P(x,x).
 \label{nested}
\end{equation}

For measurable $E\subset X$ write $\one_E:\Hh_p\to\Hh_p$ for multiplication
by its indicator, equal to one on $E$ and zero off it. This is a
self-adjoint projection. The local trace is
\begin{equation}
 \tau_P(E)=\int_E P(x,x)\,d\mu(x)
 =\sum_\alpha\|\one_Eu_\alpha\|_2^2=\Tr(P\one_EP).
 \label{traceid}
\end{equation}
Here $\Tr$ is the trace of a finite-rank operator. The last identity
follows by summing $\ip{P\one_EP u_\alpha}{u_\alpha}$ over the
basis of $\ran P$. The operator vanishes on $(\ran P)^\perp$.
In particular, $\tau_P(X)=m$. For projections onto orthogonal ranges,
concatenating orthonormal bases shows that their diagonals and local
traces add.

\subsubsection{The two estimates on the Bergman kernel}\label{sec:kernels}
The off-diagonal estimate controls the decay of the projection kernel,
while the diagonal estimate controls the norms of evaluation maps.
We first specify the measure used for each kernel.

\phantomsection\label{idx:density}Write $\rho=d\nu/dv_g$,
$\rho_{\min}=\min_X\rho$ and $\rho_{\max}=\max_X\rho$.
Smoothness, positivity and compactness give
$0<\rho_{\min}\le\rho_{\max}<\infty$. Let
$B_p^\nu(x,y):L_y^p\to L_x^p$ be the integral kernel of the orthogonal
projection onto $\acal_p$ with respect to $d\nu$. Its diagonal scalar
is the function $B_p^\nu(x)$ of the introduction. The projection
is unchanged when the inner product is multiplied by $H^D$.
For $s\in\Hh_p$ we therefore have
\[
 (P_0s)(x)=\int_X B_p^\nu(x,y)s(y)\,d\nu(y)
          =\int_X P_0(x,y)s(y)\,d\mu(y).
\]
The smooth kernels relative to these measures are thus related by
\[
 P_0(x,y)=H^{-D}B_p^\nu(x,y).
\]

To use the volume $dv_g$ in the Bergman kernel estimates while
keeping the given inner product, let $E=X\times\C$ be the trivial
holomorphic line bundle with global holomorphic frame $\mathbf 1$
and Hermitian metric $h^E$ determined by $|\mathbf 1(x)|_{h^E}^2=\rho(x)$.
This metric is smooth and positive because $\rho$ is. The map
\[
 \begin{aligned}
 \mathcal I_p:L^2(X,L^p,h^p,d\nu)&\longrightarrow
 L^2(X,L^p\otimes E,h^p\otimes h^E,dv_g),\\
 s&\longmapsto s\otimes\mathbf 1
 \end{aligned}
\]
is unitary. Indeed, every target section has a unique coefficient
$s$ in this frame up to equality almost everywhere, and
\[
 \int_X |s\otimes\mathbf 1|_{h^p\otimes h^E}^2\,dv_g
 =\int_X |s|_{h^p}^2\rho\,dv_g
 =\int_X |s|_{h^p}^2\,d\nu .
\]
The frame is holomorphic and nowhere zero, so $s\otimes\mathbf 1$
is holomorphic exactly when $s$ is. Consequently $\mathcal I_p$
intertwines the two orthogonal projections onto holomorphic sections.

Let $K_p(x,y):L_y^p\otimes E_y\to L_x^p\otimes E_x$ denote the
integral kernel of the target projection with respect to $dv_g$.
Applying this projection to $s\otimes\mathbf 1$ gives
\begin{align*}
 &\int_X K_p(x,y)(s(y)\otimes\mathbf 1(y))\,dv_g(y)\\
 &\qquad=\left(\int_X B_p^\nu(x,y)s(y)\rho(y)\,dv_g(y)\right)
                 \otimes\mathbf 1(x).
\end{align*}
The identity holds for all $s$ and the kernels are smooth. Hence,
for every $v\in L_y^p$,
\[
 K_p(x,y)(v\otimes\mathbf 1(y))
 =\rho(y)\big(B_p^\nu(x,y)v\big)\otimes\mathbf 1(x).
\]
The product metric multiplies the norm of the output coefficient
by $\sqrt{\rho(x)}$ and that of the input by $\sqrt{\rho(y)}$.
Thus the operator norm and the diagonal scalar satisfy
\begin{align*}
 |K_p(x,y)|
 &=\frac{\rho(y)\sqrt{\rho(x)}}{\sqrt{\rho(y)}}\,|B_p^\nu(x,y)|
 =\sqrt{\rho(x)\rho(y)}\,|B_p^\nu(x,y)|,\\
 K_p(x,x)&=\rho(x)B_p^\nu(x).
\end{align*}

We apply Ma and Marinescu \cite[Theorems~3.1 and~3.3]{ma2015exponential}
to $L^p\otimes E$. Our compact K\"ahler manifold is complete and has
positive injectivity radius. Smoothness and compactness bound the
curvatures of $g,L,E$, the complex structure and all their covariant
derivatives. The positivity hypothesis holds uniformly since
$\iu R^L=2\pi\omega$. In particular, their off-diagonal estimate
at derivative order zero gives the following result.
\begin{theorem}\label{idx:exp}
For the geometric data above there exist constants $c>0$, $C_{\rm exp}>0$
and an integer $p_{\rm exp}\ge1$ such that
\[
 |K_p(x,y)|\le C_{\rm exp}p^n e^{-c\sqrt p\,d_g(x,y)}
 \qquad(x,y\in X,\ p\ge p_{\rm exp}).
\]
\end{theorem}

\phantomsection\label{idx:diag}For the diagonal the
Tian--Yau--Zelditch expansion \cite{Zelditch2000Szego} gives an integer $p_{\rm diag}\ge1$ and
a constant $C_{\rm diag}>0$ such that
\[
 |K_p(x,x)-p^n|\le C_{\rm diag}p^{n-1}
 \qquad(x\in X,\ p\ge p_{\rm diag}).
\]
\phantomsection\label{idx:pzero}Set
\begin{equation}
 p_0:=\max\{p_{\rm exp},p_{\rm diag},\lceil 2C_{\rm diag}\rceil\}.
\end{equation}
For $p\ge p_0$ we have $C_{\rm diag}/p\le1/2$, so
$1/2\le p^{-n}K_p(x,x)\le3/2$. Since $H^D=p^n$,
\[
 P_0(x,x)=\frac{K_p(x,x)}{p^n\rho(x)},\qquad
 |P_0(x,y)|=\frac{|K_p(x,y)|}{p^n\sqrt{\rho(x)\rho(y)}} .
\]
With $c_0=1/(2\rho_{\max})$, $M=3/(2\rho_{\min})$ and
$C_{\rm B}=C_{\rm exp}/\rho_{\min}$, both estimates become
\begin{equation}
 |P_0(x,y)|\le C_{\rm B} e^{-c d(x,y)},\qquad c_0\le P_0(x,x)\le M.
 \label{e-berg}
\end{equation}
Write $N=N_p=\dim_\C\acal_p$. Integrating the diagonal bounds
with respect to $d\mu$ and using $\mu(X)=H^D\nu(X)$ gives
\begin{equation}
 c_0\nu(X)H^D\le N=\tau_{P_0}(X)\le M\nu(X)H^D.
 \label{rank}
\end{equation}

\subsection{The sampling mesh}

\subsubsection*{Separation and counting}\label{count}
A set of centers
$(z_i)$ is $R$-separated if $d(z_i,z_k)\ge R$ for $i\ne k$.
The \emph{open} balls $B(z_i,R)$ cover $X$ whenever the set of centers is maximal under inclusion. Indeed, a point outside the union would have distance at least $R$ from
every center, so adjoining it would preserve separation. 

For $0<\varrho\le rH$ and $t\ge0$, let $N_\varrho(x,t)$ count points of
any $\varrho$-separated family at distance at most $t\varrho$ from $x$.
Their open $\varrho/3$-balls are disjoint because $2\varrho/3<\varrho$.
They lie inside $B(x,(t+1)\varrho)$ by the triangle inequality. Hence
\[
 N_\varrho(x,t)c_v(\varrho/3)^D\le C_v(t+1)^D\varrho^D.
\]
Thus, 
\begin{equation}\label{e-c-pack}
   N_\varrho(x,t)\le C_{\rm pack}(t+1)^D,\quad C_{\rm pack}:=3^D C_v/c_v .
\end{equation}

 In particular, for $t\leq 6$ we have 
 \begin{equation}\label{e-K1}
  N_\varrho(x,t)\leq K:=\lceil 7^D C_{\rm pack}\rceil
 \end{equation}
\begin{lemma}\label{lem-mesh}
  There exists $C>0$ such that for all sufficiently large $p$, a finite
set $\Lambda\subset X$ can be chosen with
\begin{equation}
 \#(\Lambda\cap B(x,S))\le C(1+S)^D,\qquad
 \|s\|_\infty\le 2\max_{x\in\Lambda}|s(x)|\quad(s\in\acal_p).
 \label{mesh}
\end{equation}
\end{lemma} 

\begin{proof}
For $s\in\mathcal A_p$ put $M_s=\|s\|_\infty
=\max_{x\in X}|s(x)|_{h^p}$. This maximum exists by continuity
and compactness.

We first prove that there is a number $h_0>0$, independent of $p$
and $s$, such that
\begin{equation*}
 |s(x)|_{h^p}=M_s,\quad d(x,y)\le h_0
 \quad\Longrightarrow\quad |s(y)|_{h^p}\ge M_s/2 .
 \tag{$*$}
\end{equation*}
This implication will allow us to choose the sampling points
independently of the location of the maximum.

\medskip
\noindent\textit{Uniform local coordinates and frames.}
Choose finitely many holomorphic coordinate maps
$\kappa_a:U_a\to\Omega_a\subset\mathbb C^n$ and nowhere-vanishing
holomorphic frames $e_a$ of $L$ on $U_a$, together with open sets
$V_a$ whose closures are compact subsets of $U_a$ and which cover
$X$. Such a family is obtained by shrinking a trivializing coordinate
neighborhood about each point and taking a finite subcover of the
smaller neighborhoods. Define the real weight $\phi_a$ on $\Omega_a$
by
\[
 |e_a(\kappa_a^{-1}(w))|_h^2=\exp(-\phi_a(w)).
\]
Since each $\kappa_a(\overline V_a)$ is compact in $\Omega_a$ and
there are finitely many charts, there is a $\delta_0>0$ such that
its closed Euclidean $2\delta_0$-neighborhood $K_a$ is contained in
$\Omega_a$ for every $a$.

Let $|\cdot|$ denote the Euclidean norm on
$\mathbb C^n=\mathbb R^{2n}$. On the compact sets $K_a$ choose
\phantomsection\label{idx:charts}constants $\lambda>0$ and $C_\phi\ge1$ such that
\[
 \big|D(\kappa_a^{-1})_w v\big|_g\ge\lambda |v|,
 \qquad \|D^2\phi_a(w)\|_{\rm op}\le 2C_\phi
 \quad(w\in K_a,\ v\in\mathbb R^{2n}).
\]
Here $D(\kappa_a^{-1})_w$ maps $\mathbb R^{2n}$ to
$T_{\kappa_a^{-1}(w)}X$, and the second norm is the supremum of
the absolute value of the real Hessian on pairs of unit vectors.
The first bound follows by taking the minimum over $w\in K_a$ and
$|v|=1$ of a continuous positive function, since the differential
is invertible. The second follows from smoothness and compactness.
Take the minimum and maximum, respectively, over the finite family.
\phantomsection\label{idx:mesh}With $r$ as in Section~\ref{sec:scale}, set
\[
 \delta=\min\left\{\delta_0,\sqrt{\frac{\log 2}{2C_\phi}}\right\},
 \qquad h_0=\min\{1,r,\lambda\delta/8\}.
\]

Fix $x\in V_a$, put $w_x=\kappa_a(x)$, and use translated
coordinates $z=\kappa_a(\,\cdot\,)-w_x$. For $|z|\le2\delta$ write
$\phi(z)=\phi_a(w_x+z)$. If $d(x,y)\le h_0$, then
$d_g(x,y)\le\lambda\delta/(8H)$. We claim that $y\in U_a$ and
\[
 |z_y|:=|\kappa_a(y)-w_x|\le\lambda^{-1}d_g(x,y)
 \le\delta/(8H).
\]
Indeed, every piecewise smooth path from $x$ leaving the coordinate
ball $|z|<2\delta$ first meets its boundary, since the closed ball
lies in the chart. Up to this first meeting, its $g$-length is at
least $\lambda$ times the Euclidean length of its coordinate path,
hence at least $2\lambda\delta$. By the definition of distance as
an infimum, there are paths from $x$ to $y$ with lengths tending
to $d_g(x,y)<2\lambda\delta$. All sufficiently late paths in
this sequence remain in the ball. Their lengths are at least
$\lambda|z_y|$, which proves the claim on passage to the limit.

In these coordinates replace $e_a$ by the holomorphic frame
\[
 e'(z)=e_a(z)\exp\left(\frac{\phi(0)}2+
       \sum_{\alpha=1}^n\phi_{z_\alpha}(0)z_\alpha\right),
\]
where $e_a(z)$ denotes the frame at $\kappa_a^{-1}(w_x+z)$.
For $z_\alpha=u_\alpha+\mathrm i v_\alpha$ we use
$\partial_{z_\alpha}=(\partial_{u_\alpha}
-\mathrm i\partial_{v_\alpha})/2$. The exponential never vanishes.
Taking squared norms gives $|e'(z)|_h^2=e^{-\psi(z)}$, where
\[
 \psi(z)=\phi(z)-\phi(0)
       -2\operatorname{Re}\sum_{\alpha=1}^n\phi_{z_\alpha}(0)z_\alpha .
\]
Since $\phi$ is real, the term subtracted last equals
$D\phi(0)[z]$. Applying the integral remainder formula to the
smooth function $t\mapsto\phi(tz)$ on $[0,1]$ gives
\[
 |\psi(z)|=\left|\int_0^1(1-t)D^2\phi(tz)[z,z]\,dt\right|
 \le 2C_\phi |z|^2\int_0^1(1-t)\,dt=C_\phi |z|^2 .
\]

\medskip
\noindent\textit{Control near a maximum.}
Take $x$ with $|s(x)|_{h^p}=M_s$ and use the preceding frame at $x$.
The section has a unique representation $s=F(e')^{\otimes p}$ with
$F$ holomorphic on a neighborhood of $|z|\le2\delta$.
Since $\psi(0)=0$, we have $|F(0)|=M_s$. On $|z|\le2\delta/H$
the norm identity and $p=H^2$ give
\[
 |F(z)|=|s(\kappa_a^{-1}(w_x+z))|_{h^p}e^{p\psi(z)/2}
 \le M_s e^{2C_\phi\delta^2}\le 2M_s .
\]
For $d(x,y)\le h_0$ the case $y=x$ is immediate. Otherwise put
$\xi=z_y/|z_y|$ and $f(\zeta)=F(\zeta\xi)$ for complex $\zeta$
near the closed disk $|\zeta|\le 2\delta/H$. This restriction
is holomorphic since $\zeta\mapsto\zeta\xi$ is complex linear.
For $0\le t\le |z_y|\le\delta/(8H)$, the closed disk
$|\zeta-t|\le\delta/H$ lies in $|\zeta|\le2\delta/H$.
Cauchy's formula for the derivative on its positively oriented boundary gives
\[
 |f'(t)|=\left|\frac{1}{2\pi\mathrm i}
 \int_{|\zeta-t|=\delta/H}\frac{f(\zeta)}{(\zeta-t)^2}\,d\zeta\right|
 \le\frac{2\pi(\delta/H)}{2\pi}\frac{2M_s}{(\delta/H)^2}
 =\frac{2HM_s}{\delta}.
\]
Integration along the real interval $[0,|z_y|]$ now yields
\[
 |F(z_y)-F(0)|\le\int_0^{|z_y|}|f'(t)|\,dt
 \le\frac{2HM_s}{\delta}\frac{\delta}{8H}=\frac{M_s}{4}.
\]
Thus $|F(z_y)|\ge3M_s/4$. Moreover,
$p\psi(z_y)/2\le C_\phi\delta^2/128\le(\log 2)/256$.
Consequently
\[
 |s(y)|_{h^p}=|F(z_y)|e^{-p\psi(z_y)/2}
 \ge \frac34\,2^{-1/256}M_s
 \ge \frac{3}{4\sqrt2}M_s\ge \frac12 M_s .
\]
This proves $(*)$, including $s=0$, since no division by $M_s$
was used.

\medskip
\noindent\textit{Construction and counting of the mesh.}
Call a set $h_0$-separated if the $d$-distance between any two
distinct points is at least $h_0$. For fixed $p$, the metric $d$
induces the original compact topology of $X$. A finite cover by
open balls of radius $h_0/2$ therefore exists. Each such ball
contains at most one point of a separated set, since two points in the ball
would have distance strictly less than $h_0/2+h_0/2=h_0$.
Thus the process of successively adjoining points at distance at least $h_0$
from all previously chosen points terminates after finitely many
steps. Denote the resulting maximal set by $\Lambda=\Lambda_p$.
Maximality here means maximality under inclusion. It implies
\[
 X=\bigcup_{\eta\in\Lambda}B(\eta,h_0),
\]
since a point outside the union would have distance at least
$h_0$ from every member and could be adjoined. For each $s$ choose
a maximum point $x$ and then $\eta\in\Lambda$ with
$d(x,\eta)<h_0$. Applying $(*)$ at $y=\eta$ proves
\[
 \|s\|_\infty\le 2\max_{\eta\in\Lambda}|s(\eta)|_{h^p}
 \qquad(s\in\mathcal A_p).
\]

We count the mesh points using the volume constants $c_v,C_v$ of
Section~\ref{sec:scale}. Recall that $h_0\le r\le rH$.

For $x\in X$ and $S>0$ the open balls of radius $h_0/3$ about
the points of $\Lambda\cap B(x,S)$ are pairwise disjoint, since
an intersection would give a center distance less than $2h_0/3$.
They are contained in $B(x,S+h_0/3)$ by the triangle inequality.
Since $h_0/3\le rH$, comparison of volumes yields
\begin{align*}
 \#(\Lambda\cap B(x,S))\,c_v(h_0/3)^D
 &\le C_v(S+h_0/3)^D,\\
 \#(\Lambda\cap B(x,S))
 &\le \frac{C_v}{c_v}(1+3S/h_0)^D
 \le \frac{C_v}{c_v}(3/h_0)^D(1+S)^D .
\end{align*}
Here $\#$ denotes cardinality and the last inequality uses $h_0\le1$.
All constants are independent of $p$, $s$, $x$ and $S$.

Finally, the complex-linear evaluation map
\[
 \mathcal A_p\longrightarrow\bigoplus_{y\in\Lambda}L_y^p,
 \qquad s\longmapsto(s(y))_{y\in\Lambda},
\]
is injective because vanishing on $\Lambda$ forces
$\|s\|_\infty=0$. Each summand is a complex line and $\Lambda$
is finite. Hence $\dim_{\mathbb C}\mathcal A_p\le\#\Lambda<\infty$.
\end{proof}

\subsection{How to measure localization}\label{locality}
We need a measure of localization that survives products and inverse
square roots. 
We use exponential conjugation of the type introduced by Combes and Thomas.
\subsubsection*{Exponential weights on sections}
Let $\mathsf{S}:\Hh_p\to \Hh_p$ be a bounded linear map.
A function $f:X\to\R$ is $1$-Lipschitz if
$|f(x)-f(y)|\le d(x,y)$ for all $x,y$. 
For real $t$, let $e^{\pm tf}:\Hh_p\to\Hh_p$ denote multiplication
by $e^{\pm tf(y)}$ at $y$. These operators are bounded since $f$ is
continuous on the compact space $X$. Define
\[
 \mathsf{S}_t:\Hh_p\to\Hh_p,\qquad \mathsf{S}_tu=e^{tf}\mathsf{S}(e^{-tf}u).
\]
For a projection $P\le P_0$, we have
\[
 (P_t s)(x)=\int_X e^{t(f(x)-f(y))}P(x,y)s(y)\,d\mu(y).
\]

For real $t$, taking adjoints reverses the order, giving
$(\mathsf{S}^*)_t=(\mathsf{S}_{-t})^*$. We write $(P_j)_t$ to separate the stage index $j$ from the weight parameter $t$.

\begin{definition}\label{def-L}
  We say $P$ satisfies the localization estimate at length $L_*$ if for every $1$-Lipschitz function $f:X\to\R$ and all real $|t|\le 1/L_*$,
\begin{equation}
                         \|P_t-P\|\le1. \label{e-loc}
\end{equation}
\end{definition}
\begin{proposition}
  There is a fixed $L_0\ge1$ at which $P_0$ satisfies the localization estimate.
\end{proposition}
\begin{proof}
  Let $Y_t$ be the kernel of $(P_0)_t-P_0$. 
\begin{align*}
 Y_t(x,y)=(e^{t(f(x)-f(y))}-1)P_0(x,y).
\end{align*}
Since $e^u-1=u\int_0^1e^{au}\,da$ for real $u$, 
$|e^u-1|\le |u|e^{|u|}$. For real parameters satisfying $|t|\le c/2$, we obtain
\[|Y_t(x,y)|\le C_{\rm B}|t|d(x,y)e^{|t|d(x,y)}e^{-cd(x,y)}
 \le C_{\rm B}|t|d(x,y)e^{-cd(x,y)/2}.\]
Here $c$ and $C_{\rm B}$ are the constants in \eqref{e-berg}.
For integers $\ell\ge0$ set $S_\ell(x)=\{y:\ell\le d(x,y)<\ell+1\}$.
These disjoint sets cover $X$ and each lies in $B(x,\ell+1)$. Thus
\begin{align*}
 \int_X |Y_t(x,y)|\,d\mu(y)
 &\le C_{\rm B}|t|\sum_{\ell=0}^\infty
 (\ell+1)e^{-c\ell/2}\mu(S_\ell(x))\\
 &\le C_{\rm B} C_v|t|\sum_{\ell=0}^\infty
 (\ell+1)^{D+1}e^{-c\ell/2}=C_{\rm row}|t|,
\end{align*}
where\phantomsection\label{idx:row} \[C_{\rm row}=C_{\rm B} C_v\sum_{\ell=0}^\infty
 (\ell+1)^{D+1}e^{-c\ell/2}.\]
The upper bound $C_{\rm B}|t|d(x,y)e^{-cd(x,y)/2}$ is symmetric
in $x$ and $y$, even though $|Y_t(x,y)|$ need not be. Centering
the shells at $y$ therefore gives
$\int_X|Y_t(x,y)|\,d\mu(x)\le C_{\rm row}|t|$ as well.

For $u\in\Hh_p$, the integral triangle
inequality and Cauchy--Schwarz applied to $|Y_t|^{1/2}$ and
$|Y_t|^{1/2}|u|$ give
\begin{align*}
 |\left((P_0)_t-P_0\right)u(x)|^2
 &\le\left(\int_X |Y_t(x,y)|\,|u(y)|\,d\mu(y)\right)^2\\
 &\le C_{\rm row}|t|\int_X |Y_t(x,y)|\,|u(y)|^2\,d\mu(y).
\end{align*}
Integrating and exchanging the order
by Tonelli's theorem for the nonnegative measurable integrand yields
\begin{align*}
 \|\left((P_0)_t-P_0\right)u\|_2^2
 &\le C_{\rm row}|t|\int_X |u(y)|^2
 \left(\int_X |Y_t(x,y)|\,d\mu(x)\right)d\mu(y)\\
 &\le (C_{\rm row}|t|)^2\|u\|_2^2.
\end{align*}
Taking square roots and the supremum over unit $u$ gives
$\|\left((P_0)_t-P_0\right)\|\le C_{\rm row}|t|$. We therefore set
\begin{equation}\label{e-L-0}
  L_0=\max\{1,\,2/c,\,C_{\rm row}\}
\end{equation}
Indeed, $L_0\ge2/c>0$ gives $1/L_0\le c/2$, so the kernel estimate
applies throughout the interval $|t|\le1/L_0$. On this interval
$\|\left((P_0)_t-P_0\right)\|\le C_{\rm row}/L_0\le1$. 
\end{proof}

Assume $P\le P_0$, meaning that the
range of $P$ is contained in $\acal_p$, and assume \eqref{e-loc} for $P$ at
some $L_*\ge L_0$. 
We obtain the following estimate.
\begin{proposition}
  Fix $x\in X$ and a unit vector $\eta_x\in L_x^p$. Put
$v_x(y)=P(y,x)\eta_x$, as in \eqref{vx}. Then there exists $C_{\rm tail}>0$ such that
\begin{equation}\label{tail}
   \|\one_{\{d(x,\cdot)\ge s\}}v_x\|_2
       \le C_{\rm tail}e^{-s/L_*}\quad(s\ge0).
\end{equation}

\end{proposition}
\begin{proof}
  
Set $f(y)=d(x,y)$ and $\tau_*=1/L_*$. Thus \eqref{e-loc} at $t=-\tau_*$ gives
$\|P_{-\tau_*}\|\le\|P\|+\|P_{-\tau_*}-P\|\le2$.

Evaluation $\ev_x:\acal_p\to L_x^p$ sends $u$ to $u(x)$.
Since
\[
 P_0e^{\tau_* f}P_{-\tau_*}=P_0e^{\tau_* f}e^{-\tau_* f}Pe^{\tau_* f}=P_0Pe^{\tau_* f}=Pe^{\tau_* f},
\]
$\ev_xPe^{\tau_* f}:\Hh_p\to L_x^p$ factors as
$(\ev_xP_0e^{\tau_* f})P_{-\tau_*}$.
For $u\in\Hh_p$, Cauchy--Schwarz gives
\begin{align*}
 |(\ev_xP_0e^{\tau_* f})u|
 &\le C_{\rm B}\int_X e^{-(c-\tau_*)d(x,y)}|u(y)|\,d\mu(y)\\
 &\le C_{\rm B}\left(\int_X e^{-2(c-\tau_*)d(x,y)}\,d\mu(y)\right)^{1/2}\|u\|_2 .
\end{align*}
Since $\tau_*\le1/L_0\le c/2$, we have $2(c-\tau_*)\ge c$. Hence
\[
 \int_X e^{-2(c-\tau_*)d(x,y)}\,d\mu(y)
 \le\sum_{\ell\ge0}e^{-c\ell}\mu(S_\ell(x))
 \le C_v\sum_{\ell\ge0}(\ell+1)^D e^{-c\ell}=:W .
\]
Taking the operator norm and using the factorization gives
\[
 \|\ev_xPe^{\tau_* f}\|\le C_{\rm B}\sqrt W\,\|P_{-\tau_*}\|
 \le 2C_{\rm B}\sqrt W=:C_{\rm tail}.
\]
\phantomsection\label{idx:tail}This constant depends only on $C_{\rm B},C_v,D,c$.
Let $\eta_x^*:L_x^p\to\C$ send $w$ to $h_x^p(w,\eta_x)$. This
is an isometry. By \eqref{vx}, the scalar functional $r_{P,x}=\eta_x^*\ev_xP$
on $\Hh_p$ satisfies $r_{P,x}u=\langle u,v_x\rangle$. Thus
\[
 (r_{P,x}e^{\tau_* f})u=\langle e^{\tau_* f}u,v_x\rangle
 =\langle u,e^{\tau_* f}v_x\rangle .
\]
In other words, the adjoint $(r_{P,x}e^{\tau_* f})^*:\C\to\Hh_p$ sends
$1$ to $e^{\tau_* f}v_x$. Cauchy--Schwarz bounds the functional norm by
$\|e^{\tau_* f}v_x\|_2$. If this vector is nonzero, testing on the corresponding
unit vector gives equality. If it vanishes, both norms are zero.
Consequently
\[
 \|e^{\tau_* f}v_x\|_2=\|r_{P,x}e^{\tau_* f}\|=\|\ev_xPe^{\tau_* f}\|\le C_{\rm tail}.
\]
For $s\ge0$ put $E_s=\{y:d(x,y)\ge s\}$. Since $\tau_*>0$ and $f\ge s$ on $E_s$,
\begin{align*}
 \|\one_{E_s}v_x\|_2^2
 &=\int_{E_s}e^{-2\tau_* f(y)}|e^{\tau_* f(y)}v_x(y)|^2\,d\mu(y)\\
 &\le e^{-2\tau_* s}\int_X |e^{\tau_* f(y)}v_x(y)|^2\,d\mu(y)
 \le e^{-2\tau_* s}C_{\rm tail}^2 .
\end{align*}
Taking square roots and using $\tau_*=1/L_*$ proves \eqref{tail}, including $s=0$.

\end{proof}
We next quantify the dependence on the weight parameter.
\begin{proposition}
   \begin{align}
 \|P_t-P\|\le4L_*|t|\quad (|t|\le1/(2L_*)). \label{small}
\end{align}
\end{proposition}
\begin{proof}
For complex
$z$, we can also define $P_z=e^{zf}Pe^{-zf}$.
Write $z=r+ib$ with $r,b\in\R$. The operator $U_b=e^{ibf}$ on
$\Hh_p$ is unitary since its multiplier has modulus one and inverse
$e^{-ibf}$. Commuting multiplication operators on each side of $P$ gives
\[
 P_z=e^{ibf}e^{rf}Pe^{-rf}e^{-ibf}=U_bP_rU_b^{-1}.
\]
The map $U_b^{-1}$ takes the unit sphere onto itself and $U_b$
preserves lengths. Therefore $\|P_z\|=\|P_r\|$. If $|z|\le R:=1/L_*$,
then $|r|\le R$, so \eqref{e-loc} yields
\[
 \|P_z\|=\|P_r\|\le\|P\|+\|P_r-P\|\le 1+1=2 .
\]
In this calculation the value of the family $z\mapsto P_z$ at zero
is $P$. We write $P_{z=0}=P$ to avoid confusing this value with
the initial Bergman projection $P_0$.

Fix unit vectors $u,w\in\Hh_p$. Define $g:\C\to\C$ by
\[
 \begin{aligned}
 g(z)&=\langle P_z u,w\rangle\\
 &=\int_X\!\int_X e^{z(f(x)-f(y))}
 h_x^p(P(x,y)u(y),w(x))\,d\mu(y)\,d\mu(x).
 \end{aligned}
\]
Here the inner product is linear in its first argument. For fixed $p$
put $B=\max_{x,y\in X}|P(x,y)|$, finite by smoothness and compactness.
On each disk $|z|\le b$, $b>0$, the integrand and its complex derivative
are bounded in absolute value by
\[
 B(1+2\|f\|_\infty)e^{2b\|f\|_\infty}|u(y)|\,|w(x)|.
\]
Indeed, differentiation introduces the factor $f(x)-f(y)$, of modulus
at most $2\|f\|_\infty$. This majorant is integrable on $X\times X$,
since Cauchy--Schwarz gives $\|u\|_1,\|w\|_1\le\mu(X)^{1/2}$.
Fubini's theorem justifies the integral formula. At an interior point
of the disk the same majorant bounds the difference quotients for
sufficiently small increments, by integration of the derivative along
the segment joining the two parameters. Dominated convergence thus
permits differentiation under the integral. Since $b$ is arbitrary,
$g$ is entire. We need no uniformity in $p$ for this step.

We now use the preceding operator bound, which is uniform in $p$.
Cauchy--Schwarz gives $|g(z)|\le2$
on $|z|\le R$. Since $R>0$ and $g$ is holomorphic on a neighborhood
of the closed disk, Cauchy's formula gives, for integers $k\ge0$,
\[
 a_k=\frac1{2\pi i}\int_{|z|=R}\frac{g(z)}{z^{k+1}}\,dz,
 \qquad
 |a_k|\le\frac{2\pi R}{2\pi}\frac{2}{R^{k+1}}
 =2R^{-k}=2L_*^k .
\]
The constant coefficient is $g(0)=\langle Pu,w\rangle$. For real
$|t|\le R/2$ put $\sigma_{\rm loc}=L_*|t|\le1/2$. The Taylor series converges
absolutely there. Subtracting its constant term gives
\begin{align*}
 |\langle (P_t-P)u,w\rangle|
 &=|g(t)-g(0)|=\left|\sum_{k=1}^\infty a_k t^k\right|\\
 &\le 2\sum_{k=1}^\infty \sigma_{\rm loc}^k
 =\frac{2\sigma_{\rm loc}}{1-\sigma_{\rm loc}}\le 4\sigma_{\rm loc}=4L_*|t|.
\end{align*}

For a fixed $u$, if $h=(P_t-P)u$ is nonzero, choose $w=h/\|h\|_2$
to get $|\langle h,w\rangle|=\|h\|_2$. The bound also holds for
$h=0$. Taking the supremum over unit $u$ proves \eqref{small}.

\end{proof}

\section{The Choosing Lemma}\label{sec:choosing}
With $\log$ denoting the natural logarithm, we put $I(s)=s-1-\log s$
for $s>0$. Since $I(1)=0$ and $I'(s)=1-1/s$ is negative below one and
positive above one, we have $I(s)>0$ for every $s>0$ with $s\neq 1$.

In this section we prove the following lemma.
\begin{lemma}\label{lem-choose}
Fix a positive integer $K$ and a parameter satisfying $0<\epsilon<1$. Define the constants $c_1=\min\{I(3/4)/2,I(3/2)\},\qquad c_\epsilon=\epsilon^2/64$. Choose $\theta$ so that $0<\theta\le\frac{\epsilon^2}{256}$. Let $m\ge 2/\theta$ be an integer,
$k=\lfloor\theta m\rfloor$, and suppose that we are given at most $K$ complex-linear contractions
$A_b:\C^{d_b}\to\C^m$ with $d_b\le\theta m$ and a set of $\iota$ vectors
$v$ in $\C^m$. If
$2\iota e^{-c_1\theta m}+2K e^{-c_\epsilon m}<1$
with the constants $c_1,c_\epsilon$ defined above, there is an isometry
$J:\C^k\to\C^m$ with
\[
 \|J^*v\|^2\ge(\theta/4)\|v\|^2\quad\text{for each specified }v,
 \qquad \|J^* A_b\|\le\epsilon\quad\text{for every }b .
\]
\end{lemma}
Here a contraction is a complex-linear map satisfying $\|A_bx\|\le\|x\|$ for all $x$.
Since $0<\epsilon<1$ and $\theta m\ge2$,
the integer $k=\lfloor\theta m\rfloor$ satisfies
\[
 1\le\theta m/2\le\theta m-1\le k\le\theta m<m .
\]

On $\mathbb C^r$ use $\langle x,y\rangle=\sum_{i=1}^r x_i\overline{y_i}$
and $\|x\|^2=\langle x,x\rangle$. A star denotes the adjoint
(conjugate transpose), and $I_r$ the identity on $\mathbb C^r$.
A unitary matrix $U:\mathbb C^m\to\mathbb C^m$ satisfies
$U^*U=UU^*=I_m$. Its columns $u_1,\ldots,u_m$ form an orthonormal
basis.

Write $\mathbb P(E)$ for the probability of an event $E$.
For two random variables $X,Y$ with values in the same space, we use the following notation for equality in distribution, where the sets under consideration are the Borel subsets of that space.
\[
 X\stackrel{\rm d}{=}Y
 \quad\text{if}\quad
 \mathbb P(X\in B)=\mathbb P(Y\in B)\quad\text{for every such }B.
\]

\subsection{Two random variables}
By Haar's theorem, the compact unitary group carries a probability measure invariant under both left and right multiplication by fixed unitary matrices. 
Choose $U$ uniformly from the unitary group $\mathrm U(m)$. The invariance
means $VU\mathcal{W}\stackrel{\rm d}{=}U$ for all fixed unitary $V,\mathcal{W}$.

 Multiplication and inversion $U\mapsto U^*$
are continuous.
For $U\in \mathrm U(m)$, let $u_i$ be the $i$-th column.
Define the maps
\[
 J:\mathbb C^k\to\mathbb C^m,\quad Jz=\sum_{i=1}^k z_i u_i,
 \qquad J^*:\mathbb C^m\to\mathbb C^k,\quad
 J^*v=(\langle v,u_i\rangle)_{i=1}^k .
\]
Orthonormality gives $J^*J=I_k$, so $\|Jz\|=\|z\|$.
The map $JJ^*:\mathbb C^m\to\mathbb C^m$ fixes the first $k$
columns and vanishes on their orthogonal complement. It is therefore
the orthogonal projection onto the span of the first $k$ columns $u_i$. For a fixed unit vector $v$,
\[
 \|JJ^*v\|^2=\|J^*v\|^2
 =\sum_{i=1}^k|\langle v,u_i\rangle|^2
 =\sum_{i=1}^k|(U^*v)_i|^2.
\]
Let $Z=(Z_1,\ldots,Z_m)\in\C^m$ have independent standard complex
Gaussian entries. Each $Z_i$ has density $\pi^{-1}e^{-|z|^2}$ with
respect to planar Lebesgue measure on $\C$. Independence gives the
joint density $\pi^{-m}e^{-\|z\|^2}$ on $\C^m$. A unitary matrix $\mathcal{W}$
preserves both the Euclidean norm and Lebesgue measure, so a change of
variables gives $\mathcal{W}Z\stackrel{\rm d}{=}Z$.

Define
$Y=Z/\|Z\|$ when $Z\ne0$ and set $Y=(0,\ldots,0,1)$ when $Z=0$. Thus $Y$ lies on the sphere
$\mathbb S=\{w\in\mathbb C^m:\|w\|=1\}$. Since
$\mathcal{W}Z/\|\mathcal{W}Z\|=\mathcal{W}(Z/\|Z\|)$ whenever $Z\ne0$, it follows that
$\mathcal{W}Y\stackrel{\rm d}{=}Y$.
\begin{proposition}
  We have $U^*v\stackrel{\rm d}{=}Y$. 
\end{proposition}
\begin{proof}
  On the left, we express a
fixed unit vector in a random orthonormal basis. On the right, we
normalize a Gaussian vector in the fixed coordinate basis.

For any fixed $w\in\mathbb S$, extend $v$ and $w$ separately to
orthonormal bases. Mapping the first basis to the second in order
defines a unitary $V$ with $Vv=w$. By Haar invariance,
$V^*U\stackrel{\rm d}{=}U$, whence
\[
 U^*w=U^*Vv=(V^*U)^*v\stackrel{\rm d}{=}U^*v .
\]
Thus for each Borel set $B\subseteq\mathbb S$ the number
$\mathbb P(U^*w\in B)$ is independent of the choice of $w$.

Choose $U$ and $Z$ independently. Write $\mu_{\rm H}$ for the distribution
of $U$ and $\sigma$ for that of $Y$. The joint distribution of $U,Y$
is then $\mu_{\rm H}\times\sigma$. We compute the probability of the
\emph{same event} $U^*Y\in B$ in two orders. The map
$(\mathcal{W},w)\mapsto \mathcal{W}^*w$ is continuous, so the function equal to one
when $\mathcal{W}^*w\in B$ and zero otherwise is measurable. It is bounded
by one on a probability space, hence integrable. Fubini's theorem
therefore permits both orders of integration.

First hold the direction $w$ fixed and average over the basis.
Since $U^*w\stackrel{\rm d}{=}U^*v$,
\[
 \mathbb P(U^*Y\in B)
 =\int_{\mathbb S}\mathbb P(U^*w\in B)\,d\sigma(w)
 =\mathbb P(U^*v\in B).
\]
Next hold the unitary matrix $\mathcal{W}$ fixed and average over the direction.
Since $\mathcal{W}^*$ is unitary and $\mathcal{W}Y\stackrel{\rm d}{=}Y$
\[
 \mathbb P(U^*Y\in B)
 =\int_{\mathrm U(m)}\mathbb P(\mathcal{W}^*Y\in B)\,d\mu_{\rm H}(\mathcal{W})
 =\mathbb P(Y\in B).
\]
Equating the two answers proves the proposition.
\end{proof}
\begin{corollary}\label{cor-j-s-s}
  Fix a unit vector $v\in\C^m$. Let $X_i=|Z_i|^2$ and $S_\ell=\sum_{i=1}^{\ell}X_i$ for
$1\le\ell\le m$. Then
\begin{equation}
  \|J^*v\|^2=\sum_{i=1}^k|(U^*v)_i|^2
 \ \stackrel{\rm d}{=}\ \sum_{i=1}^k|Y_i|^2
 =\frac{\sum_{i=1}^k|Z_i|^2}{\sum_{i=1}^m|Z_i|^2}
 =\frac{S_k}{S_m}\quad\text{almost surely}.
\end{equation}
\end{corollary}
Indeed, $S_m=0$ only if $Z=0$, an event of probability zero
because $Z$ has a density. The ratio may be set to zero there.
For $t\geq 0$, we have
\begin{align*}
 \mathbb P(X_i\le t)
 &=\frac1\pi\int_0^{2\pi}\int_0^{\sqrt t}e^{-r^2}r\,dr\,d\varphi\\
 &=\int_0^{\sqrt t}2r e^{-r^2}\,dr
 =\int_0^t e^{-u}\,du=1-e^{-t}.
\end{align*}
For $t<0$ the probability is zero.
Thus $X_i$ has density $e^{-u}$ for $u\ge0$ and zero for $u<0$.
Write $\mathbb E$ for expectation. For real $t<1$, the independence
of the $X_i$ and their common density give
\begin{align*}
 \mathbb E e^{tS_\ell}
 &=\mathbb E\prod_{i=1}^{\ell}e^{tX_i}
 =\prod_{i=1}^{\ell}\mathbb E e^{tX_i}\\
 &=\left(\int_0^\infty e^{-(1-t)u}\,du\right)^\ell
 =\left(\left[-\frac{e^{-(1-t)u}}{1-t}\right]_0^\infty\right)^\ell
 =(1-t)^{-\ell}.
\end{align*}

\subsection{Probability estimates}
\begin{proposition}\label{prop-prob}
For every fixed $v\in\C^m$,
\begin{equation}
 \mathbb P\!\left\{\|J^*v\|^2<\frac{\theta}{4}\|v\|^2\right\}
 \le 2e^{-c_1\theta m}.
\end{equation}
For every fixed $w\in\C^m$ in the closed unit ball,
\begin{equation}
    \mathbb P\{\|J^*w\|>\epsilon/2\}\le 2e^{-\epsilon^2m/32}
 \qquad(\|w\|\le1).
  \end{equation}
\end{proposition}
\begin{proof}
For $s>0$, $s\ne1$, choose $t=1-1/s<1$. If $s>1$, let
$\mathcal{E}_{s,\ell}=\{S_\ell\ge s\ell\}$. If $0<s<1$, let $\mathcal{E}_{s,\ell}=\{S_\ell\le s\ell\}$.
In the first case $t>0$ and in the second $t<0$, so in both cases
$tS_\ell\ge ts\ell$ on $\mathcal{E}_{s,\ell}$. Writing $\mathbf1_{\mathcal{E}_{s,\ell}}$ for the function
equal to one on $\mathcal{E}_{s,\ell}$ and zero elsewhere gives
\[
 e^{ts\ell}\mathbf1_{\mathcal{E}_{s,\ell}}\le e^{tS_\ell}.
\]
Taking expectations and dividing by $e^{ts\ell}>0$, we obtain
\[
 \mathbb P(\mathcal{E}_{s,\ell})\le e^{-ts\ell}(1-t)^{-\ell}
 =e^{-(s-1)\ell}s^\ell=e^{-\ell I(s)} .
\]

To prove the first estimate,
observe that if $S_k\ge3k/4$ and $S_m\le3m/2$, then, whenever $S_m>0$,
\[
 \frac{S_k}{S_m}\ge\frac{3k/4}{3m/2}
 =\frac{k}{2m}\ge\frac{\theta}{4}.
\]

For each fixed unit vector $v$, Corollary~\ref{cor-j-s-s} implies
\begin{align*}
 \mathbb P\{\|J^*v\|^2<\theta/4\}&=\mathbb P\{\frac{S_k}{S_m}<\theta/4\}\\
 &\le\mathbb P(S_k<3k/4)+\mathbb P(S_m>3m/2)\\
 &\le e^{-k I(3/4)}+e^{-m I(3/2)}
 \le 2e^{-c_1\theta m}.
\end{align*}
Indeed $k\ge\theta m/2$, $m\ge\theta m$, and $c_1$ was chosen
no larger than either $I(3/4)/2$ or $I(3/2)$.
For $v\ne0$, apply this bound to the unit vector $v/\|v\|$.
Since $\|J^*(v/\|v\|)\|^2=\|J^*v\|^2/\|v\|^2$, the event for the
unit vector is exactly the event in the first estimate. For $v=0$
the strict inequality defines the empty event.

For the second estimate, set $u=\epsilon^2/4$. If $S_m\ge m/2$ and $S_k\le um/2$, then
$S_k/S_m\le(um/2)/(m/2)=u$. For a fixed unit vector $w$, this gives
\[
 \mathbb P\{\|J^*w\|>\epsilon/2\}
 \le\mathbb P(S_m<m/2)+\mathbb P(S_k>um/2).
\]
The first term on the right-hand side is bounded by $e^{-m I(1/2)}$.
Since $\log 2\geq \frac{7}{12}$, we have $I(1/2)\ge1/12>\epsilon^2/32=u/8$.
For the second term, $S_k>um/2$ implies $e^{S_k/2}>e^{um/4}$.
Since $\mathbb E e^{tS_\ell}=(1-t)^{-\ell}$, letting $t=1/2$ gives
\begin{align*}
 \mathbb P(S_k>um/2)
 &\le e^{-um/4}\mathbb E e^{S_k/2}
 =e^{-um/4}2^k\\
 &\le \exp\bigl(m(-u/4+\theta\log2)\bigr)
 \le e^{-um/8}.
\end{align*}
The last inequality uses $\theta\le\epsilon^2/256=u/64\le u/8$.
We have therefore proved
\[
 \mathbb P\{\|J^*w\|>\epsilon/2\}\le 2e^{-\epsilon^2m/32}
 \qquad(\|w\|=1).
\]
If $0<\|w\|\le1$, then
$\|J^*w\|=\|w\|\cdot\|J^*(w/\|w\|)\|\le\|J^*(w/\|w\|)\|$.
For $w=0$ the event is empty. This completes the proof.

\end{proof}
Thus the probability that any of the $\iota$
specified vectors fails its lower bound is at most $2\iota e^{-c_1\theta m}$.

\begin{proposition}\label{prop-tb}
For each listed contraction put $T_b=J^*A_b:\C^{d_b}\to\C^k$.
Then
\begin{equation}
 \mathbb P\!\left\{\|T_b\|\le\epsilon
          \text{ for every listed }b\right\}\ge1-2K e^{-\epsilon^2m/64}.
\end{equation}
\end{proposition}
\begin{proof}
For an empty list the event is certain. Any map with $d_b=0$ has
norm zero, so we may omit it. For each remaining $b$, we estimate
$\|T_b\|=\sup_{\|x\|=1}\|T_bx\|$ by testing a finite set of unit vectors.

Choose points on the unit sphere of $\C^{d_b}$ successively, keeping
pairwise distances at least $1/2$. The open balls of radius $1/4$
about the chosen points are disjoint, since a point of intersection
would force two centers to be less than $1/2$ apart. By the triangle
inequality all these balls lie in the open ball of radius $5/4$ about
the origin. In $\C^{d_b}=\R^{2d_b}$, a ball of radius $r$ has volume
$r^{2d_b}$ times that of the unit ball. Thus at every step the number
$N$ of chosen points satisfies
\[
 N(1/4)^{2d_b}\le(5/4)^{2d_b},\qquad N\le5^{2d_b}.
\]
The process therefore stops after finitely many choices. Denote the
resulting set by $\mathcal N_b$. Maximality implies that every unit
vector is at distance less than $1/2$ from some point of $\mathcal N_b$.
For $e\in\mathcal N_b$,
$\|A_be\|\le1$, so Proposition~\ref{prop-prob} applies to the fixed vector $w=A_be$.
Since $d_b\le\theta m$, the union bound gives
\begin{align*}
 \mathbb P\{\text{some }b,\ e\in\mathcal N_b
                \text{ satisfy }\|T_be\|>\epsilon/2\}
 &\le 2K\,5^{2\theta m}e^{-\epsilon^2m/32}\\
 &=2K\exp\bigl(m(2\theta\log5-\epsilon^2/32)\bigr)\\
 &\le 2K e^{-\epsilon^2m/64}.
\end{align*}
Indeed $e^2>1+2+2=5$ by the exponential series, so $\log5<2$
and $2\theta\log5\le4\theta\le\epsilon^2/64$.

Outside this exceptional event, $\|T_be\|\le\epsilon/2$ holds
simultaneously for every $b$ and $e\in\mathcal N_b$. Fix such a $b$
and any unit vector $x\in\C^{d_b}$. Choose $e\in\mathcal N_b$ with
$\|x-e\|<1/2$. Linearity and the operator norm inequality give
\[
 \|T_bx\|\le\|T_be\|+\|T_b(x-e)\|
 \le\epsilon/2+\|T_b\|\|x-e\|
 \le\epsilon/2+\|T_b\|/2 .
\]
Taking the supremum over $x$ gives
$\|T_b\|\le\epsilon/2+\|T_b\|/2$. Subtracting $\|T_b\|/2$ and
multiplying by two proves $\|T_b\|\le\epsilon$. This proves the proposition.
\end{proof}
\begin{proof}[Proof of the lemma]
The same random matrix $U$ is used for every vector and every map.
By Propositions~\ref{prop-prob} and \ref{prop-tb}, the probability that $J$ fails to satisfy at least one of the requirements of the lemma is at most
\[
 2\iota e^{-c_1\theta m}+2K e^{-c_\epsilon m}<1
\]
by hypothesis. 
Thus the complementary event has positive probability and hence is
nonempty. Fix one matrix $U$ in this event. Its first $k$ columns
give the required isometry $J$.
\end{proof}
\section{Selecting subspaces within a layer}\label{layer}
\subsection*{Fixing the constants}
The key point is that the final bound must be independent of the power $p$, the layer $j$, the center of each ball, and the mesh point. To make these dependencies explicit, we collect the main constants here. The estimates that determine some of them appear later in the proof. 
 
We fix
\phantomsection\label{idx:eps}\[\epsilon=\frac{1}{8K},\quad\theta=\frac{\epsilon^2}{256},\quad q=1-\theta/8\in(0,1).\]
We also let 
\phantomsection\label{idx:prob}\[a=c_0c_v,\quad C_F=C_{\rm pack}(1+h_0^{-1})^D,\quad \alpha_{\rm pr}=c_1\theta a/2, \]
 where $c_1$ is defined in Lemma~\ref{lem-choose}. Let 
 \[\delta_{\rm pr}=\epsilon^2a/128=a/(8192K^2),
 \qquad C_{\rm pr}=\frac{12C_F}{\alpha_{\rm pr}^3}+\frac{2K}{\delta_{\rm pr}} . \]
\phantomsection\label{idx:far} \[C_{\rm far}=8C_{\rm pack}\sum_{l=6}^\infty(l+2)^D e^{-(l-6)},\quad \rho_0=\max\{1,\frac12\log(8C_{\rm far})\}\]
\phantomsection\label{idx:capture}Set $C_0=2C_{\rm tail}^2$, where
$C_{\rm tail}$ is the constant in \eqref{tail}.
\phantomsection\label{idx:beta}With $L_0$ from \eqref{e-L-0}, set
\[
 \beta=\max\{L_0,2,4C_2,4+C_4\}.
\]
The estimates \eqref{e-32} and \eqref{e-c4} determine $C_2$ and $C_4$
independently of $A$ and $\beta$. With $\beta$ fixed, take
$C_{\rm near}$ and $C_\beta$ as in Section~\ref{subsec-keeping}.
Finally, define
\phantomsection\label{idx:A}\[
\begin{aligned}
 A=\max\Bigg\{&4,\ \rho_0\beta,\
 \left(\frac{4}{a\theta}\right)^{1/n},\ (2C_{\rm pr})^{1/n},\\
 &\frac{\beta C_0 C_v}{a},\quad \frac{\beta C_0}{M},\quad
 \left(\frac{4\sqrt2(C_{\rm near}+\beta C_\beta)}{a}\right)^{2/3}
 \Bigg\}.
 \end{aligned}\]

\subsection{Three estimates to carry from one step to the next}\label{sec:three}
Let $P_j:\Hh_p\to\Hh_p$ project orthogonally onto $\V_j$ in
\eqref{overview}. The scalar $A$ below controls the growth of the radii,
$\beta$ controls the length after orthogonalization, and $L_j$ is a
positive number distinct from the line bundle $L$.
Take radii $R_j=A^{(j+1)^2}$ for $j=0,1,\ldots$. Use $L_0$ as before and $L_j=\beta R_{j-1}$ for $j\ge1$, with
$\beta$ as fixed above, independently of $A$. Put $J_*=\min\{j:R_j>rH\}$.
The minimum exists since $A>1$. We construct a decreasing sequence of projections
$P_j$ for $0\le j\le J_*$. The assertions to be maintained are
\begin{align}
 &P_j\le P_0,\qquad P_j\text{ satisfies \eqref{e-loc} at } L_j,
      \label{indloc}\\
 &\tau_{P_j}(B(x,S))\ge a\,2^{-j} S^D
      \quad(x\in X,\ R_j/2\le S\le rH),\label{indtrace}\\
 &P_j(x,x)\le M q^j\quad(x\in\Lambda).\label{inddiag}
\end{align}
At $j=0$, localization follows from \eqref{e-L-0} and the diagonal
bound from \eqref{e-berg}. For every radius in \eqref{indtrace},
integrating $P_0(y,y)\ge c_0$ gives
$\tau_{P_0}(B(x,S))\ge c_0\mu(B(x,S))\ge c_0c_v S^D=aS^D$. 
The lower bound for the local trace decreases faster than the upper bound for the diagonal.
Only \eqref{inddiag} is restricted to the mesh.

Fix $0\le j<J_*$ and write $R=R_j$, $P=P_j$ and $L_*=L_j$.
At $j=0$ we have $R/L_*=A/L_0\ge A/\beta$. At $j\ge1$ we have
$R/L_*=A^{(j+1)^2-j^2}/\beta=A^{2j+1}/\beta$. In either case
\[
 \frac{R}{L_*}\ge\frac{A^{2j+1}}{\beta}\ge\rho_0\ge1,
 \qquad L_*\ge L_0 .
\]
We will use the following bound twice. Since $e^x\ge x$ for $x>0$ and
$A\ge4$,
\[
 e^{-2R/L_*}\le\frac{L_*}{2R}
 \le\frac{\beta}{2A}A^{-2j}\le\frac{\beta}{2A}2^{-j}.
\]
Choose a maximal family of $R$-separated centers
$z_i$ as in \eqref{e-c-pack}. Define $\mathcal{C}_i=B(z_i,R)$ and $B_i=B(z_i,2R)$.
By \eqref{e-c-pack}, the overlap of the $B_i$ is bounded by the constant $K$,
which also bounds the number of other centers at
distance less than $6R$ from any given center.

\subsection{Finding directions concentrated in a ball}
The core balls $\mathcal{C}_i$ cover $X$. The larger radius of $B_i$ ensures
that an evaluation vector centered in $\mathcal{C}_i$ has little mass outside
$B_i$. To identify a subspace of concentrated sections, we measure concentration
by the operator
\[
 D_{B_i}:\V_j\longrightarrow\V_j,\qquad
 v\longmapsto P(\one_{B_i}v).
\]
It is the restriction of $P\one_{B_i}P$ to $\V_j$.
It is self-adjoint because both projections are self-adjoint and
reversing the order of the factors leaves the product unchanged. For $v\in\V_j$,
\[
 \ip{D_{B_i}v}{v}=\ip{\one_{B_i}v}{Pv}
 =\int_{B_i}|v(y)|^2d\mu(y)\in[0,\|v\|_2^2].
\]
The finite-dimensional self-adjoint spectral theorem gives an
orthonormal eigenbasis. The eigenvalue of each unit eigenvector equals the fraction
of its squared norm inside $B_i$.

Let $\E_i$ be the span of the eigenvectors with eigenvalues at least
$1/2$ and let $\Pi_i:\Hh_p\to\Hh_p$ project orthogonally onto $\E_i$.
Every vector in $\E_i$ has at least half its squared norm inside
$B_i$, by expanding in this eigenbasis. Put $m_i=\dim\E_i$.
Write $N_j=\dim\V_j$ and order the eigenvalues of $D_{B_i}$,
counted with multiplicity, as
$1\ge\lambda_1\ge\cdots\ge\lambda_{N_j}\ge0$.
Exactly the first $m_i$ eigenvalues are at least $1/2$, including
every eigenvalue equal to the threshold. Since $P\one_{B_i}P$
vanishes on $\V_j^\perp$, \eqref{traceid} gives
\[
 \tau_P(B_i)=\Tr(D_{B_i})=\sum_{\alpha=1}^{N_j}\lambda_\alpha
 \ge\sum_{\alpha=1}^{m_i}\lambda_\alpha
 \ge \sum_{\alpha=1}^{m_i}\tfrac12=\frac{m_i}{2}.
\]
The first inequality follows by dropping nonnegative terms. The second uses
the threshold defining $\E_i$. Empty sums are zero. Using
$P(y,y)\le P_0(y,y)$ and the volume upper bound in Section~\ref{scaled-volumes} at radius $2R$ gives
\begin{equation}
             m_i\le2\tau_P(B_i)\le C_\tau R^D, \label{upperm}
\end{equation}
for some fixed constant $C_\tau$. 
For $x\in \mathcal{C}_i$ take $v_x$ from \eqref{vx} for this $P$.
For an eigenvalue $\lambda<1/2$ we have $1\le 2(1-\lambda)$,
and for $\lambda\ge1/2$ we have $0\le 2(1-\lambda)$.
The resulting quadratic form inequality $P-\Pi_i\le 2(P-P\one_{B_i}P)$ holds
on each eigenvector and both sides vanish off $\ran P$. Hence
\begin{align}
 P(x,x)-\Pi_i(x,x)
 &=\|(P-\Pi_i)v_x\|^2 \nonumber\\
 &\le2\big(\|v_x\|^2-\|\one_{B_i} v_x\|^2\big)
   =2\|\one_{X\setminus B_i} v_x\|^2
 \le C_0 e^{-2R/L_*}.\label{capture}
\end{align}
Indeed, for $x\in\mathcal C_i$ and $y\notin B_i$, the triangle
inequality gives $d(x,y)\ge2R-d(x,z_i)>R$. Squaring \eqref{tail}
at $s=R$ and multiplying by two gives the coefficient $C_0$ above.
Since $R\le rH$, we may use \eqref{indtrace} with $S=R$.
The volume bound gives $\mu(\mathcal C_i)\le C_vR^D$, and the estimate
in Section~\ref{sec:three} together with $A\ge\beta C_0C_v/a$ gives
\[
 C_0C_v e^{-2R/L_*}\le\frac{\beta C_0C_v}{2A}A^{-2j}
 \le \frac a2\,2^{-j}.
\]
Integrating \eqref{capture} over $\mathcal C_i$ therefore yields
\begin{equation}\label{lowerm}
 \begin{aligned}
 m_i&\ge\tau_{\Pi_i}(\mathcal C_i)
 \ge\tau_P(\mathcal C_i)-C_0 C_v R^D e^{-2R/L_*}\\
 &\ge(a2^{-j}-C_0 C_v e^{-2R/L_*})R^D
 \ge (a/2)2^{-j}R^D .
 \end{aligned}
\end{equation}

\subsection{Constructing the selected maps one ball at a time}\label{ordered}
\subsubsection*{Preparing the balls}
For \emph{every} ball $B_i$ choose an orthonormal basis
$(w_{i,\alpha})_{\alpha=1}^{m_i}$ of $\E_i$. These choices can be
made independently. A \emph{synthesis map} takes coefficients and
forms the corresponding linear combination of basis sections.
Its adjoint recovers the coefficients of the orthogonal projection.
We write $\mathbf{y}$ for a coefficient vector in the domain of the map
in question and $y_\alpha$ for its $\alpha$-th coordinate.
For the full local basis, these maps are
\[
 V_i:\C^{m_i}\to\Hh_p,\quad \mathbf{y}\mapsto\sum_\alpha y_\alpha w_{i,\alpha},
 \qquad V_i^*:\Hh_p\to\C^{m_i},\quad
 v\mapsto(\ip{v}{w_{i,\alpha}})_\alpha.
\]
For the standard coordinate vector $e_\alpha\in\C^{m_i}$,
$V_i e_\alpha=w_{i,\alpha}$. This is what we mean by a
\emph{column} of a map into a space of sections. Orthonormality
gives $V_i^*V_i=I$ and $V_iV_i^*=\Pi_i$. In particular,
$\ran V_i=\E_i$ and $\|V_i \mathbf{y}\|_2=\|\mathbf{y}\|$. This description uses
all $m_i$ directions at each ball, before the selection made using
Lemma~\ref{lem-choose}.

Relabel the finitely many centers, carrying all
their data with them, so that $m_1\le\cdots\le m_{n_j}$, where $n_j$
here counts the balls. Resolve ties arbitrarily. Put
$k_i=\lfloor\theta m_i\rfloor$.
At ball $i$, the test vectors in $\C^{m_i}$ are
\[
 V_i^*v_x,\qquad x\in \mathcal{C}_i\cap\Lambda .
\]
Let $\iota_i$ denote the number of these tests. The mesh is
$h_0$-separated, and $h_0\le rH$. Applying \eqref{e-c-pack} with
$\varrho=h_0$ and $t=R/h_0$, and using $R\ge1$, gives
\[
 \iota_i\le C_{\rm pack}(1+R/h_0)^D\le C_F R^D .
\]

\subsubsection*{Checking the hypotheses of Lemma~\ref{lem-choose}}
We check the two numerical conditions before making any choices at
the centers. The dimension estimate must hold even for the smallest
$m_i$, and the probability bound must allow for all $\iota_i$ tests
at that center. Both follow from the same lower bound on $R^n$.

Since $K=\lceil 7^D C_{\rm pack}\rceil$ is a positive integer, we have $0<\epsilon=1/(8K)\le1/8<1$, and our choice
$\theta=\epsilon^2/256$ attains the allowed upper bound.
As $j\ge0$, $n\ge1$ and $A\ge4$, we have $n(j+1)^2\ge(j+1)^2\ge j$ and hence
\[
 R^n=A^{n(j+1)^2}\ge A^j\ge 2^j .
\]
In particular, $2^{-j}R^n\ge1$. Using $D=2n$ in \eqref{lowerm}
and then $R\ge A\ge(4/(a\theta))^{1/n}$, we find
\[
 m_i\ge\frac a2\,2^{-j}R^{2n}
     =\frac a2 R^n(2^{-j}R^n)
     \ge\frac a2 R^n
     \ge\frac a2\,\frac{4}{a\theta}=\frac2\theta .
\]
Thus $k_i=\lfloor\theta m_i\rfloor$ is positive and has exactly
the value required in the lemma.

For the probability estimate, recall that $c_\epsilon=\epsilon^2/64$.
Multiplying the lower bound $m_i\ge(a/2)R^n$ by the two positive
coefficients in the exponents gives
\[
 c_1\theta m_i\ge\frac{c_1\theta a}{2}R^n=\alpha_{\rm pr}R^n,
 \qquad
 c_\epsilon m_i\ge\frac{\epsilon^2a}{128}R^n=\delta_{\rm pr}R^n .
\]
For $x>0$ the terms of the exponential series are nonnegative,
so $e^x\ge x^3/6$ and $e^x\ge x$. We use the cubic bound for
the tests because their number can grow like $R^{2n}$. The linear
bound suffices for the at most $K$ contractions. Since
$\alpha_{\rm pr}$ and $\delta_{\rm pr}$ are positive, we obtain
\begin{align*}
 2\iota_i e^{-c_1\theta m_i}
 &\le 2C_F R^{2n}e^{-\alpha_{\rm pr}R^n}
 \le 2C_F R^{2n}\frac{6}{\alpha_{\rm pr}^3 R^{3n}}
 =\frac{12C_F}{\alpha_{\rm pr}^3 R^n},\\
 2K e^{-c_\epsilon m_i}
 &\le 2K e^{-\delta_{\rm pr}R^n}
 \le\frac{2K}{\delta_{\rm pr}R^n}.
\end{align*}
Finally, $A\ge(2C_{\rm pr})^{1/n}$ implies
$R^n\ge A^n\ge2C_{\rm pr}$. Adding the two estimates yields
\begin{align*}
 2\iota_i e^{-c_1\theta m_i}+2K e^{-c_\epsilon m_i}
 &\le \frac1{R^n}
 \left(\frac{12C_F}{\alpha_{\rm pr}^3}+\frac{2K}{\delta_{\rm pr}}\right)\\
 &=\frac{C_{\rm pr}}{R^n}\le\frac12<1 .
\end{align*}
This bounds the failure probability at the current center for
\emph{any fixed} admissible choices at earlier centers. We can
therefore choose one successful map at a time. No sum of failure
probabilities over the centers or layers is needed.

\subsubsection*{The first ball}
Apply Lemma~\ref{lem-choose} with $m=m_1$, $k=k_1$, the test vectors
just given for $i=1$, and \emph{no contractions}. The overlap
condition is vacuous. The lemma supplies an isometry
$J_1:\C^{k_1}\to\C^{m_1}$. We can now define
\[
 T_1:\C^{k_1}\longrightarrow\Hh_p,\qquad T_1\mathbf{y}=V_1(J_1\mathbf{y}).
\]
Its range is $V_1(\ran J_1)\subset\E_1$. It preserves norms
because both factors do. Keep this choice fixed.

\subsubsection*{The subsequent balls $i>1$}
Suppose that for each $\ell<i$ we have chosen an isometry
$J_\ell:\C^{k_\ell}\to\C^{m_\ell}$ and formed
$T_\ell=V_\ell J_\ell:\C^{k_\ell}\to\Hh_p$.
List the indices in $\{\ell<i:d(z_i,z_\ell)<6R\}$ as
$\ell_1,\ldots,\ell_s$. The packing bound gives $s\le K$.
The index $b$ gives the position in this list, and $\ell_b$ is
the center index. For instance, if the earlier neighbors are
balls $3$ and $7$, we may use $\ell_1=3$ and $\ell_2=7$.

For $1\le b\le s$, put $d_b=k_{\ell_b}$ and define
\[
 A_b:\C^{d_b}\xrightarrow{\ T_{\ell_b}\ }\Hh_p
                  \xrightarrow{\ V_i^*\ }\C^{m_i},\qquad
 A_b\mathbf{y}=V_i^*T_{\ell_b}\mathbf{y} .
\]
The first map forms a linear combination of the selected sections
at the earlier ball. The second takes its inner products with the
full basis at the current ball. Since $V_i$ is an isometry,
$V_iV_i^*=\Pi_i$, and $T_{\ell_b}$ is an isometry, we get
\[
 \|A_b\mathbf{y}\|=\|V_iA_b\mathbf{y}\|_2=\|\Pi_i T_{\ell_b}\mathbf{y}\|_2
 \le\|T_{\ell_b}\mathbf{y}\|_2=\|\mathbf{y}\|.
\]
Thus $A_b$ is a contraction. The order of the balls gives
\[
 d_b=\lfloor\theta m_{\ell_b}\rfloor
 \le\theta m_{\ell_b}\le\theta m_i .
\]
This explains why the earlier map must describe the selected
directions. Using $V_i^*V_{\ell_b}$ would give domain dimension
$m_{\ell_b}$, which can equal $m_i$ and then exceeds $\theta m_i$.

The list has at most $K$ members, each a contraction with the
required domain dimension. When $s=0$ this condition is vacuous.
The dimension and probability bounds proved above apply to these
fixed earlier choices. We can therefore use Lemma~\ref{lem-choose}
with $m=m_i$, $k=k_i$, the $\iota_i$ test vectors and these $s$ maps.
The lemma therefore gives an isometry $J_i:\C^{k_i}\to\C^{m_i}$. Define
\[
 T_i=V_iJ_i,\qquad
 \C^{k_i}\xrightarrow{\ J_i\ }\C^{m_i}
             \xrightarrow{\ V_i\ }\Hh_p .
\]
Since $T_i^*T_i=J_i^*V_i^*V_iJ_i=J_i^*J_i=I_{k_i}$,
this completes the induction over the balls. Here $I_{k_i}$
denotes the identity of $\C^{k_i}$. Each application requires
success only at the current ball with all earlier choices fixed.

\subsubsection*{Properties of $T_i$}
For any ball, let $e_a$ be the $a$-th coordinate vector of
$\C^{k_i}$ and let $(J_i)_{\alpha a}$ be entry $\alpha$ of
$J_i e_a$. Then the selected sections and their linear combinations are
\[
 u_{i,a}=T_i e_a=\sum_{\alpha=1}^{m_i}(J_i)_{\alpha a}w_{i,\alpha},
 \qquad T_i\mathbf{y}=\sum_{a=1}^{k_i}y_a u_{i,a}.
\]
The identity $T_i^*T_i=I_{k_i}$ says exactly that the $u_{i,a}$
are orthonormal. Thus $V_i$ uses all $m_i$ basis sections of $\E_i$,
whereas $T_i$ uses $k_i$ orthonormal linear combinations of them.

For $x\in \mathcal{C}_i\cap\Lambda$, the identity $T_i^*=J_i^*V_i^*$ and
the first conclusion of Lemma~\ref{lem-choose} give
\begin{equation}
 \|T_i^*v_x\|^2
 \ge(\theta/4)\|V_i^*v_x\|^2
 =(\theta/4)\|\Pi_i v_x\|_2^2
 =(\theta/4)\Pi_i(x,x). \label{select}
\end{equation}
The last equality is \eqref{nested}. For each earlier neighbor,
the second conclusion gives
$\|T_i^*T_{\ell_b}\|=\|J_i^*A_b\|\le\epsilon$.
Reversing the two indices replaces the operator by its adjoint,
which has the same norm. Hence
\begin{equation}
 \|T_i^*T_k\|\le\epsilon\qquad(i\ne k,\ d_{ik}<6R). \label{near}
\end{equation}
The selected columns are orthonormal within each ball. For columns
from different balls, we have only bounds on their overlap. Our next
goal is to orthonormalize all the columns in the layer simultaneously.

\subsection*{Distant balls}

We want to represent each column as the
projection of an input supported in $B_i$. Let $D_i$ be the
matrix of $D_{B_i}|_{\E_i}$ on $\C^{m_i}$.
In coordinates $D_i=V_i^*\one_{B_i}V_i$. Then $I/2\le D_i\le I$,
and invariance of $\ran\Pi_i$ under $P\one_{B_i}P$ gives
$P\one_{B_i}V_i=V_iD_i$. Thus $D_i$ is the matrix of the restricted concentration operator in
the chosen orthonormal basis. Its eigenvalues lie in $[1/2,1]$,
so those of $D_i^{-1}$ lie in $[1,2]$. Define
\begin{equation}
       F_i:\C^{m_i}\to\Hh_p,\qquad F_i a=\one_{B_i}V_iD_i^{-1}a .
\end{equation}
Thus
\[
 \|F_i\|\le2,\qquad P F_i=V_i.
\]

\begin{proposition}
  When $d_{i\ell}=d(z_i,z_\ell)\ge6R$, we have \begin{equation}
     \|T_i^*T_\ell\| \le 8e^{-(d_{i\ell}-4R)/L_*}.
  \end{equation}
\end{proposition}
\begin{proof}
Take $f(y)=\inf_{w\in B_\ell}d(y,w)$ and $t=1/L_*$. The triangle
inequality gives $f(y)\le d(y,y')+f(y')$ and its reverse with
$y,y'$ exchanged. Hence $|f(y)-f(y')|\le d(y,y')$ as required.
We have $f=0$ on $B_\ell$. For $y\in B_i$ and $w\in B_\ell$,
\[
 d(y,w)\ge d_{i\ell}-d(z_i,y)-d(z_\ell,w)\ge d_{i\ell}-4R .
\]
Taking the infimum over the second point gives the same lower bound for $f(y)$. Let $M_t:\Hh_p\to\Hh_p$ multiply a section by $e^{tf}$.
Then $M_tF_\ell=F_\ell$ and
$\|M_{-t}F_i\|\le2e^{-(d_{i\ell}-4R)/L_*}$ by the support property.
The multiplier $M_{-t}$ is self-adjoint since its weight is real. Since $P$ satisfies the localization estimate at length $L_*$,
$\|P_t-P\|\le1$, $P_t=M_tPM_{-t}$. Thus $\|P_t\|\le1+\|P\|\le2$.
Using $P=M_{-t}P_tM_t$ now gives
\begin{align*}
 \|T_i^*T_\ell\|
 &=\|J_i^*V_i^*V_\ell J_\ell\|\le\|V_i^*V_\ell\|\\
 &=\|(M_{-t}F_i)^*P_t(M_tF_\ell)\|\\
 &\le 2e^{-(d_{i\ell}-4R)/L_*}\cdot 2\cdot 2
 =8e^{-(d_{i\ell}-4R)/L_*}.
\end{align*}
Here $\|J_i^*\|=\|J_\ell\|=1$. This bound for distant balls holds for every choice of the isometries. 
\end{proof}
\subsection{The Gram matrix estimate}
Define $\E=\bigoplus_{i=1}^{n_j}\C^{k_i}$ with
$\|a\|^2=\sum_i\|a_i\|^2$ for $a=(a_i)_i$. Define
\[
 T:\E\to\Hh_p,\quad Ta=\sum_iT_i a_i.
\]
Then \[T^*:\Hh_p\to\E,\quad T^*s=(T_i^*s)_i .\]
The Gram operator \[G=T^*T:\E\to\E\] satisfies
$(Ga)_i=\sum_\ell T_i^*T_\ell a_\ell$.
\begin{thm}
      \begin{equation}
            \|G-I\|=\sup_{a\ne0}\frac{\|(G-I)a\|}{\|a\|}
 \le\frac14.
      \end{equation}
\end{thm}
\begin{proof}
Let $I$ denote the identity on $\E$. $B_{i\ell}:\C^{k_\ell}\to\C^{k_i}$, the blocks of $G-I$, have norms $b_{i\ell}$, where
\[
 B_{ii}=T_i^*T_i-I_{k_i}=0,\qquad
 B_{i\ell}=T_i^*T_\ell\ (i\ne\ell),\qquad b_{i\ell}=\|B_{i\ell}\|.
\]

By \eqref{e-c-pack},
\[
 \#\{\ell:d_{i\ell}\le uR\}\le C_{\rm pack}(u+1)^D.
\]
For integers $l\ge6$ the shell $lR\le d_{i\ell}<(l+1)R$ contains
at most $C_{\rm pack}(l+2)^D$ centers. The first distant shell includes centers at distance exactly $6R$.

Since $R/L_*\ge\rho_0$, the distant estimate gives
$b_{i\ell}\le8e^{-(l-4)\rho_0}$ in shell $l\ge6$.
Combining this with \eqref{near}, we obtain
\begin{align*}
 \sum_\ell b_{i\ell}
 &=\sum_{\ell\ne i,\ d_{i\ell}<6R}b_{i\ell}
   +\sum_{l=6}^\infty\ \sum_{lR\le d_{i\ell}<(l+1)R} b_{i\ell}\\
 &\le K\epsilon+8C_{\rm pack}\sum_{l=6}^\infty(l+2)^D e^{-(l-4)\rho_0}\\
 &\le \frac18+C_{\rm far}e^{-2\rho_0}\le \frac14.
\end{align*}

 Since
$B_{\ell i}=B_{i\ell}^*$, $b_{\ell i}=b_{i\ell}$, so every column
sum is also at most $1/4$.

Fix $a\in\E$. The triangle inequality followed by scalar
Cauchy--Schwarz for the two lists
$(\sqrt{b_{i\ell}})_\ell$ and $(\sqrt{b_{i\ell}}\|a_\ell\|)_\ell$
gives
\begin{align*}
 \|\left((G-I)a\right)_i\|^2
 &\le\left(\sum_\ell\|B_{i\ell}a_\ell\|\right)^2
 \le\left(\sum_\ell b_{i\ell}\|a_\ell\|\right)^2\\
 &\le\left(\sum_\ell b_{i\ell}\right)
       \left(\sum_\ell b_{i\ell}\|a_\ell\|^2\right)
 \le\frac14\sum_\ell b_{i\ell}\|a_\ell\|^2 .
\end{align*}
Sum over the output index $i$, interchange the two finite sums,
and use the column estimate.
\begin{align*}
 \|(G-I)a\|^2
 &=\sum_i\|\left((G-I)a\right)_i\|^2
 \le\frac14\sum_i\sum_\ell b_{i\ell}\|a_\ell\|^2\\
 &=\frac14\sum_\ell\left(\sum_i b_{i\ell}\right)\|a_\ell\|^2
 \le\frac1{16}\sum_\ell\|a_\ell\|^2=\frac1{16}\|a\|^2 .
\end{align*}
Taking square roots and then the supremum over nonzero $a$ gives
\[
 \|G-I\|=\sup_{a\ne0}\frac{\|(G-I)a\|}{\|a\|}
 \le\frac14.
\]
This completes the proof.
\end{proof}

\section{Verifying the three induction hypotheses}\label{sec:induction}

\subsection{Orthonormalizing the whole layer at once}
We first extend the weights of Section~\ref{locality} to the
coefficient space $\E=\bigoplus_i\C^{k_i}$. This allows us to
measure displacement from each center even after the columns
from different centers have been mixed.

\subsubsection*{Changing the input and output weights}
Let $\mathsf{S}$ be a bounded linear map between two Hilbert spaces.
Either space can be $\Hh_p$ or a finite orthogonal sum of Euclidean
spaces $\C^{k_i}$ indexed by centers $z_i\in X$, with squared norm
the sum of squared Euclidean norms. Write $\|\mathsf{S}\|$ for the supremum
of the output norms over all unit inputs. We take this norm to be zero when the domain is the zero space.
Fix a $1$-Lipschitz function $f:X\to\R$.
For each such space $Y$, define $M_f^Y:Y\to Y$ as follows.
On sections in $\Hh_p$, it acts by pointwise multiplication by $f$.
On a coefficient space, it multiplies each block by the value of $f$ at the corresponding center.
In particular, for the two spaces used here we have
\[
 (M_f^{\Hh_p}s)(y)=f(y)s(y),\qquad
 M_f^{\E}(b_i)_i=(f(z_i)b_i)_i .
\]
Both operators are self-adjoint since $f$ is real, and their norms
are at most $\sup_X|f|$, finite by continuity and compactness.
For $t\in\C$, the norm-convergent exponential series defines
$e^{tM_f^Y}:Y\to Y$. In the two formulas above it replaces $f$
by $e^{tf}$. The inverse of $e^{tM_f^Y}$ is $e^{-tM_f^Y}$.

For $\mathsf{S}:Y_{\rm in}\to Y_{\rm out}$ put
$f_{\rm in}=M_f^{Y_{\rm in}}$ and $f_{\rm out}=M_f^{Y_{\rm out}}$.
The subscripts specify the space on which the same $f$ acts.
Define
\[
 \mathsf{S}_t:Y_{\rm in}\to Y_{\rm out},\qquad
 \mathsf{S}_t u=e^{tf_{\rm out}}\bigl(\mathsf{S}(e^{-tf_{\rm in}}u)\bigr).
\]
This convention agrees with the earlier definition in Section~\ref{locality}.

For $\mathsf{S}:\E\to\Hh_p$ let $\mathsf{S}_i:\C^{k_i}\to\Hh_p$ be its restriction
to slot $i$, obtained by filling the other slots with zeros.
For each $b=(b_i)_i\in\E$ the following identity holds for
$\mu$-almost every $y\in X$, since elements of $\Hh_p$ are
equivalence classes of square-integrable sections.
\[
 (\mathsf{S}_t b)(y)=e^{tf(y)}\sum_i \mathsf{S}_i(e^{-tf(z_i)}b_i)(y)
           =\sum_i e^{t(f(y)-f(z_i))}(\mathsf{S}_i b_i)(y).
\] Whenever the range of \(\mathsf{S}\) consists of continuous sections, we use their continuous representatives, in which case the identity holds for every \(y\in X\).
For $\mathsf{S}:\E\to \E$, write $\mathsf{S}_{i\ell}:\C^{k_\ell}\to\C^{k_i}$
for its block from slot $\ell$ to slot $i$. The same computation gives
$(\mathsf{S}_t)_{i\ell}=e^{t(f(z_i)-f(z_\ell))}\mathsf{S}_{i\ell}$.

Let $D':Y_1\to Y_2$ and
$\mathsf{S}:Y_2\to Y_3$ be bounded maps and put $M_a=M_f^{Y_a}$ for
$a=1,2,3$. Then as maps from $Y_1$ to $Y_3$,
\[
 \mathsf{S}_t(D')_t=e^{tM_3}\mathsf{S}e^{-tM_2}e^{tM_2}
 D'e^{-tM_1}=(\mathsf{S}D')_t .
\]
For real $t$, taking adjoints reverses the order, giving
$(\mathsf{S}^*)_t=(\mathsf{S}_{-t})^*$. On $\Hh_p$ we abbreviate $e^{tM_f^{\Hh_p}}$
to $e^{tf}$. We write $(P_j)_t$ to separate the stage index $j$
from the weight parameter $t$.

\subsubsection*{The projection onto the selected subspace}
Recall that $T_i:\C^{k_i}\to\Hh_p$ is an isometry and
$T_i=V_iJ_i=PF_iJ_i$. Thus the synthesis map $T$ of the preceding
section factors through the map $F$ defined below. For
$b=(b_i)_i\in\E$ we have
\[
 F:\E\to\Hh_p,\quad Fb=\sum_iF_iJ_i b_i,\qquad
 T:\E\to\Hh_p,\quad Tb=PFb=\sum_iT_i b_i.
\]
The map $F$ combines inputs supported in the individual balls. The adjoint $T^*:\Hh_p\to\E$
sends $v$ to $(T_i^*v)_i$. The Gram operator $G=T^*T:\E\to\E$
therefore has blocks $T_i^*T_\ell:\C^{k_\ell}\to\C^{k_i}$.
The pointwise
Cauchy--Schwarz inequality on the overlapping supports, of which there are at most $K$ at any point,
gives $\|Fb\|^2\le K\sum_i\|F_i J_i b_i\|^2\le4K\|b\|^2$.
Applying the preceding weight formulas to $T$ and $G$ gives
\[
 (T_tb)(y)=\sum_i e^{t(f(y)-f(z_i))}(T_i b_i)(y),\qquad
 (G_t)_{i\ell}=e^{t(f(z_i)-f(z_\ell))}T_i^*T_\ell .
\]
 Since $\|G-I\|\le1/4$, $G$ is invertible and all its eigenvalues are
in $[3/4,5/4]$. By the spectral theorem, the map
$G^{-1/2}:\E\to\E$ multiplying each eigenvector by
$\lambda^{-1/2}$ is well defined, self-adjoint and invertible.
Put $U:\E\to\Hh_p$, $Ua=T(G^{-1/2}a)$. Then
\[
 U^*U=G^{-1/2}T^*TG^{-1/2}=G^{-1/2}GG^{-1/2}=I,
 \qquad {\Ran} U={\Ran} T .
\]
The last equality uses the surjectivity of $G^{-1/2}$. 
The orthonormalization formula $U=TG^{-1/2}$
is known as L\"{o}wdin symmetric orthogonalization in quantum chemistry. 
The map
$Q=UU^*:\Hh_p\to\Hh_p$ is self-adjoint, satisfies
$Q^2=U(U^*U)U^*=Q$, and fixes ${\Ran}U$. Thus it projects onto
${\Ran}T\subseteq\V_j$ and $PQ=QP=Q$ implies
$(P-Q)^2=P-Q=(P-Q)^*$. For each $i$, $T_i a_i$ is $Ta$ with
all other entries zero. Hence $QT_i=T_i$ and $T_i^*Q=T_i^*$,
even though orthonormalizing can mix columns from different centers.
We define
\[
  P_{j+1}=P-Q.
\]
 Let $U_i$ denote the restriction of $U$
to coefficient block $i$. The maps $U_i$ are isometries, and their ranges
are mutually orthogonal. Although the range of $U_i$ may differ
from that of $T_i$, the \emph{whole} range of $Q$ contains $\ran T_i$.
\subsubsection*{Decrease of the diagonal at every mesh point}
For any orthogonal projection $S$ onto a subspace of $\V_j$,
choose an orthonormal basis $(s_r)_r$ of its range. Its integral
kernel relative to $d\mu$ is the fiber map
$S(x,y):L_y^p\to L_x^p$ sending $\xi$ to
$\sum_r h_y^p(\xi,s_r(y))s_r(x)$, since integrating against a section
gives its orthogonal expansion. On the diagonal, this acts by the scalar
\[
 S(x,x)=\sum_r |s_r(x)|_{h^p}^2
 =\sum_r|\ip{s_r}{v_x}|^2=\|Sv_x\|_2^2
\]
by the definition of $v_x$ and the fact that the fiber is one-dimensional.
Fix $x\in\Lambda$. The core balls cover $X$, so choose $i$ with
$x\in\mathcal C_i$. The range of $T_i$ lies in the range of $Q$.
Hence $T_i^*Q=T_i^*$ and, since $T_i$ is an isometry, $\|T_i^*\|=1$.
Using \eqref{select} and then \eqref{capture} gives
\begin{align*}
 Q(x,x)&=\|Qv_x\|_2^2\ge\|T_i^*Qv_x\|^2=\|T_i^*v_x\|^2\\
 &\ge\frac{\theta}{4}\Pi_i(x,x)
 \ge\frac{\theta}{4}\bigl(P(x,x)-C_0e^{-2R/L_*}\bigr).
\end{align*}
The estimate of Section~\ref{sec:three}, $A\ge\beta C_0/M$ and
$q=1-\theta/8\ge1/2$ imply
\[
 \frac{\theta C_0}{4}e^{-2R/L_*}
 \le\frac{\theta\beta C_0}{8A}2^{-j}
 \le\frac{\theta M}{8}2^{-j}\le\frac{\theta M}{8}q^j .
\]
Since $P_{j+1}=P-Q$ projects orthogonally onto
$\V_j\cap\W_j^\perp$, where $\W_j=\ran U=\ran T$, we obtain
\begin{align*}
 P_{j+1}(x,x)&=P(x,x)-Q(x,x)\\
 &\le(1-\theta/4)P(x,x)+(\theta C_0/4)e^{-2R/L_*}\\
 &\le(1-\theta/4)Mq^j+(\theta/8)Mq^j=Mq^{j+1}.
\end{align*}
This proves \eqref{inddiag} for the next layer.

\subsection{The inverse square root preserves localization}
The matrix $G^{-1/2}$ can mix columns from different centers.
We need to bound the mass that this operation transfers far from each center. We first estimate the effect of weights on $F$ and $P$,
then pass to $G$ and finally to its inverse square root. In all
these estimates $f$ is any real $1$-Lipschitz function.
We show that the new localization length can be taken to be ${\beta}R$
with a fixed ${\beta}$. Consider real parameters satisfying $|t|\le 1/({\beta} R)$ with ${\beta}\ge2$.
On the support of each $F_i$, $|f(y)-f(z_i)|\le2R$. Thus
\[
 |e^{t(f(y)-f(z_i))}-1|\le2e^{2/{\beta}}R|t|.
\]
At $y$, the $i$-th term of $(F_t-F)b$ is
$(e^{t(f(y)-f(z_i))}-1)(F_iJ_ib_i)(y)$. Therefore
\[
 \|(F_t-F)b\|_2^2
 \le K(2e^{2/{\beta}}R|t|)^2\sum_i\|F_iJ_i b_i\|_2^2
 \le 16Ke^{4/{\beta}}R^2|t|^2\|b\|^2 .
\]
We now choose the constants in a way that works for every
$\beta\ge2$ simultaneously. Since $2/\beta\le1$ and
$R|t|\le1/\beta\le1/2$, taking square roots and then the supremum
over unit vectors $b\in\E$ gives
\[
 \|F_t-F\|\le4e^{2/\beta}\sqrt K\,R|t|
 \le4e\sqrt K\,R|t|.
\]
Here $e$ is the base of the natural logarithm. By Section~\ref{sec:three},
$L_*=L_j\le R$. Thus $|t|\le1/(2R)\le1/(2L_*)$, as required
in \eqref{small}. Also, \eqref{indloc} and \eqref{e-loc} give
\[
 \|P_t-P\|\le4L_*|t|\le4R|t|,\qquad
 \|P_t\|\le\|P\|+\|P_t-P\|\le 1+1=2 .
\]
The weights on the intermediate space cancel, so $T_t=P_tF_t$.
Using $\|F\|\le2\sqrt K$ from the preceding subsection, we obtain
\begin{align*}
 T_t-T&=P_t(F_t-F)+(P_t-P)F,\\
 \|T_t-T\|&\le\|P_t\|\,\|F_t-F\|+\|P_t-P\|\,\|F\|\\
 &\le 2\cdot4e\sqrt K\,R|t|+4R|t|\cdot2\sqrt K
 = C_1R|t|,
\end{align*}
where $C_1:=8(e+1)\sqrt K$. Applying the same estimate at $-t$
and using the adjoint identity gives
\[
 \|(T^*)_t-T^*\|=\|(T_{-t}-T)^*\|=\|T_{-t}-T\|\le C_1R|t|.
\]
Since $\|G-I\|\le1/4$, we have
$\|T\|^2=\|T^*T\|=\|G\|\le1+1/4=5/4$. Consequently
\[
 \|T_t\|\le\|T\|+\|T_t-T\|\le\sqrt5/2+C_1/2 .
\]
Using $G_t=(T^*)_tT_t$ and $\|T^*\|=\|T\|$ now yields
\begin{align*}
 G_t-G&=\big((T^*)_t-T^*\big)T_t+T^*(T_t-T),\\
 \|G_t-G\|&\le\|(T^*)_t-T^*\|\,\|T_t\|+\|T^*\|\,\|T_t-T\|\\
 &\le C_1R|t|(\sqrt5/2+C_1/2)+(\sqrt5/2)C_1R|t|\\
 &=C_2R|t|,
\end{align*}
where $C_2:=C_1(\sqrt5+C_1/2)$. Both constants depend only on the
packing bound $K$. Collecting the estimates gives
\begin{equation}\label{e-32}
\begin{aligned}
 \|I-G\|&\le \tfrac14, &\quad \|P_t-P\|&\le4L_j|t|,\\
 \|T_t-T\|&\le C_1R|t|, & \|G_t-G\|&\le C_2R|t|.
\end{aligned}
\end{equation}
Here $|t|\le 1/({\beta}R)$, ${\beta}\ge2$, and $C_1,C_2$ are independent of
$p,j,R,t,\beta$ and the matrix dimensions. Since $\beta\ge4C_2$
by our initial choice, we obtain
\[
 \|I-G_t\|\le\|I-G\|+\|G-G_t\|\le1/4+C_2/\beta\le1/2 .
\]

The argument for the conjugated inverse square root does not require
$G_t$ to be self-adjoint. The scalar binomial series for
$(1-z)^{-1/2}$ on $|z|<1$ has coefficients
$b_\ell^{\rm bin}=4^{-\ell}\binom{2\ell}{\ell}\in[0,1]$ for integers $\ell\ge0$. Diagonalizing $G$ with
$\|I-G\|\le1/4$ and then conjugating the convergent series gives
\[
 (G^{-1/2})_t=\sum_{\ell\ge0} b_\ell^{\rm bin} (I-G_t)^\ell .
\]
Consequently, \begin{align*}
 \|(G^{-1/2})_t\|
 &\le \sum_{\ell=0}^\infty b_\ell^{\rm bin}\|(I-G_t)^\ell\|\\
 &\le \sum_{\ell=0}^\infty b_\ell^{\rm bin}\|I-G_t\|^\ell
 \le \sum_{\ell=0}^\infty (1/2)^\ell=2 .
\end{align*}
For $\mathsf{D}_1=I-G_t$, $\mathsf{D}_2=I-G$ and $\ell\ge1$, telescoping gives
\[
 \mathsf{D}_1^\ell-\mathsf{D}_2^\ell=\sum_{h'=0}^{\ell-1}\mathsf{D}_1^{h'}(\mathsf{D}_1-\mathsf{D}_2)\mathsf{D}_2^{\ell-1-h'}.
\]
Each term has norm at most $2^{1-\ell}\|G_t-G\|$ since both
$\|\mathsf{D}_1\|$ and $\|\mathsf{D}_2\|$ are at most $1/2$. \begin{align*}
 \|\mathsf{D}_1^\ell-\mathsf{D}_2^\ell\|
 &\le\sum_{r=0}^{\ell-1}\|\mathsf{D}_1\|^r\|G_t-G\|\|\mathsf{D}_2\|^{\ell-1-r}\\
 &\le\sum_{r=0}^{\ell-1}2^{-r}2^{-(\ell-1-r)}\|G_t-G\|
 =\ell\,2^{1-\ell}\|G_t-G\|.
\end{align*}
The constant terms of the series cancel. Hence
\begin{align*}
 \|(G^{-1/2})_t-G^{-1/2}\|
 &\le\sum_{\ell=1}^\infty b_\ell^{\rm bin}\|\mathsf{D}_1^\ell-\mathsf{D}_2^\ell\|\\
 &\le\left(\sum_{\ell=1}^\infty\ell\,2^{1-\ell}\right)\|G_t-G\|
 =4\|G_t-G\|\le4C_2R|t|.
\end{align*}

By cancellation of the coefficient weights,
$U_t=T_t(G^{-1/2})_t$. Add and subtract $T(G^{-1/2})_t$ to get
\begin{align*}
 U_t-U
 &=T_t(G^{-1/2})_t-T(G^{-1/2})_t+T(G^{-1/2})_t-TG^{-1/2}\\
 &=(T_t-T)(G^{-1/2})_t+T\big((G^{-1/2})_t-G^{-1/2}\big).
\end{align*}
Since $\|T\|^2=\|T^*T\|=\|G\|\le1+\|G-I\|\le5/4$, the preceding
bounds give
\begin{align*}
 \|U_t-U\|
 &\le\|T_t-T\|\|(G^{-1/2})_t\|
       +\|T\|\|(G^{-1/2})_t-G^{-1/2}\|\\
 &\le2\|T_t-T\|+4\|T\|\|G_t-G\|\\
 &\le2C_1R|t|+4(\sqrt5/2)C_2R|t|
 =C_3R|t|,
\end{align*}
where \phantomsection\label{idx:three}$C_3:=2C_1+2\sqrt5\,C_2$.
For the adjoint
$U^*:\Hh_p\to\E$, write the weights as
\[
 \begin{aligned}
 M_t:\Hh_p\to\Hh_p,\qquad &(M_t s)(y)=e^{tf(y)}s(y),\\
 D_t:\E\to\E,\qquad &(D_t b)_i=e^{tf(z_i)}b_i .
 \end{aligned}
\]
For real $t$ both multipliers are self-adjoint. Thus
\[
 (U_{-t})^*=(M_{-t}UD_t)^*=D_tU^*M_{-t}=(U^*)_t .
\]
In general $(U^*)_t\ne(U_t)^*$. The estimate for $U_t-U$ holds
at $-t$ as well because the interval for $t$ is symmetric. Thus
\[
 \|(U^*)_t-U^*\|=\|(U_{-t}-U)^*\|=\|U_{-t}-U\|\le C_3R|t|.
\]
Since $U^*U=G^{-1/2}GG^{-1/2}=I$, we have
$\|U\|=\|U^*\|=1$ and $Q=UU^*$ projects orthogonally onto $\ran U$.
It follows that
\[
 \|(U^*)_t\|\le\|U^*\|+\|(U^*)_t-U^*\|
 \le1+C_3R|t|\le1+C_3/\beta\le1+C_3/2.
\]

\subsubsection*{Estimating the difference of the products}
Conjugation gives $Q_t=U_t(U^*)_t$. Inserting $U(U^*)_t$ yields
\begin{align*}
 Q_t-Q
 &=U_t(U^*)_t-U(U^*)_t+U(U^*)_t-UU^*\\
 &=(U_t-U)(U^*)_t+U\big((U^*)_t-U^*\big),\\
 \|Q_t-Q\|
 &\le\|U_t-U\|\|(U^*)_t\|+\|U\|\|(U^*)_t-U^*\|\\
 &\le C_3R|t|(1+C_3/2)+C_3R|t|
 =C_4R|t|,
\end{align*} where \begin{equation}\label{e-c4}
  C_4=2C_3+C_3^2/2 .
\end{equation}

Since $\ran U=\ran T\subseteq\V_j$, the next projection is
$P_{j+1}=P_j-Q=P-Q$. Using $L_j\le R$ gives
\begin{align*}
 \|(P_{j+1})_t-P_{j+1}\|
 &=\|(P_t-P)-(Q_t-Q)\|\\
 &\le4L_j|t|+C_4R|t|\le(4+C_4)R|t|\le(4+C_4)/{\beta}.
\end{align*}
The constants $C_3,C_4$ depend only on $C_1,C_2$, so this
choice is independent of $p$ and $j$. With $L_{j+1}={\beta}R_j$ we obtain
\[
 \|(P_{j+1})_t-P_{j+1}\|\le1
          \qquad\text{for every real } |t|\le1/L_{j+1}.
\] This proves
\eqref{indloc}. Our choice of $\beta$ also ensures $L_{j+1}\ge L_0$.
For $f=d(\cdot,z_i)$ and $t=1/({\beta}R)$, $f(z_i)=0$ and
$\|U_t\|\le 1+\frac{C_3}{\beta}$. Consequently
\begin{align}
 \|\one_{\{d(\cdot,z_i)\ge s\}}U_i\|&\le (1+\frac{C_3}{\beta}) e^{-s/({\beta}R)},\label{block1}\\
 \|\ev_x U_i\|&\le C e^{-d(x,z_i)/({\beta}R)}.\label{block2}
\end{align}
In \eqref{block1} multiply the output by $e^{tf}$ and bound its norm
by $\|U_t\|$. For \eqref{block2}, use $U=P_0U$ and
$e^{tf(x)}\ev_x U_i=\ev_x (P_0)_t(U_t)_i$.
The row of $(P_0)_t$ has bounded norm by \eqref{e-berg}, since
$t\le1/L_0$ and $|f(x)-f(y)|\le d(x,y)$. These are estimates for
a whole block in operator norm.

Here $U_i:\C^{k_i}\to\acal_p\subset\Hh_p$ is the map that inserts
coefficients into slot $i$ of $\E$, fills the other slots with
zeros and applies $U$. Thus $\ev_xU_i$ takes values in $L_x^p$.
Although a weighted section need not be holomorphic, the output
of $(P_0)_t$ is a continuous multiplier times a holomorphic section.
In the preceding identity, evaluation on this range means evaluation
of that continuous representative.

\subsection{Keeping enough local dimension for the next step}\label{subsec-keeping}
Even a small global loss of rank could exhaust the available
directions in one region. To exclude this, count the removed dimensions
near a test ball using the trace of the \emph{current} projection.
Outside a buffer around the ball we use the decay of entire blocks.
The buffer width $h'$ below is the geometric mean of the two radii.
Thus $h'/S=\sqrt{R/S}$ is small while $h'/R=\sqrt{S/R}$ is large.
Fix $R_{j+1}/2\le S\le rH$. If this interval is empty, there is
nothing to check. Write $E=B(x,S)$, $d_i=d(x,z_i)$,
$u=S/R$ and $h'=\sqrt{RS}$. Since $A\ge4$,
$u\ge R_{j+1}/(2R_j)=A^{2j+3}/2\ge 32$. Thus $h'\ge 2R$ and
$2h'\le S$, so $h'+2R\le 2h'\le S$.

For each $i$, let $e_b$ be the $b$th standard coordinate vector in
$\C^{k_i}$. The contribution of block $i$ to the local trace on $E$ is
\[
 \mathcal L_i(E):=\sum_{b=1}^{k_i}\|\one_E U_i e_b\|_2^2 .
\]
The sections $U_i e_b$ form an orthonormal basis of $\ran Q$ as $i,b$
vary. Thus $\tau_Q(E)=\sum_i\mathcal L_i(E)$ and
$\mathcal L_i(E)\le k_i$ since each section has norm one.
Split the centers according to whether $d_i\le S+h'$ or $d_i>S+h'$.
For the first group, $k_i\le\theta m_i$ and \eqref{upperm} give
\begin{align*}
 \sum_{d_i\le S+h'} k_i
 &\le 2\theta\sum_{d_i\le S+h'}\tau_P(B_i)\\
 &\le 2K\theta\,\tau_P(B(x,S+h'+2R))\\
 &\le 2K\theta\,\tau_P(E)+C_{\rm near}\,h' S^{D-1}\\
 &\le \tfrac14\tau_P(E)+C_{\rm near} u^{-1/2}S^D,
\end{align*}
where \begin{equation}\label{e-c-near}
  C_{\rm near}:=2^{D+1}DK\theta MC_v.
\end{equation}

The second line uses the overlap bound and the inclusion of these $B_i$
in the larger ball. For the third, put $\eta=h'+2R\le\min\{S,2h'\}$.
Since $S+\eta\le2S\le2rH$, the shell estimate in
Section~\ref{scaled-volumes} gives
\begin{align*}
 \mu(B(x,S+\eta)\setminus E)
 &\le b_+v_D\big((S+\eta)^D-S^D\big)
 \le C_v D\int_S^{S+\eta}t^{D-1}\,dt\\
 &\le C_vD\eta(2S)^{D-1}\le 2^D D C_v h'S^{D-1}.
\end{align*}
Multiplying by $2K\theta M$ gives precisely
$C_{\rm near}h'S^{D-1}$ because $P(y,y)\le P_0(y,y)\le M$
on the shell. The last line uses $2K\theta\le1/4$ and $h'/S=u^{-1/2}$.
The estimate counts dimensions from the \emph{actual}
local trace of $P$. Replacing it throughout by the initial trace
would give no contraction at late stages.

\paragraph{Distant centers.}
Fix $i$ with $d_i>S+h'$. Every $y\in E$ satisfies
$d(y,z_i)\ge d_i-d(x,y)>d_i-S$. Applying the block decay estimate
\eqref{block1} at $s=d_i-S>0$ yields
\[
 \|\mathbf 1_E U_i\|
 \le\|\mathbf 1_{\{d(\cdot,z_i)\ge d_i-S\}}U_i\|
 \le\left(1+\frac{C_3}{\beta}\right)e^{-(d_i-S)/(\beta R)} .
\]
Here we use the operator norm for maps from the Euclidean coefficient space to
$\mathcal H_p$. Squaring the estimate and applying it to each unit
coordinate vector gives
\[
 \mathcal L_i(E)\le k_i\left(1+\frac{C_3}{\beta}\right)^2
                   e^{-2(d_i-S)/(\beta R)} .
\]
To make the dimension factor explicit, use the same $C_\tau$ as in
\eqref{upperm}. Since $P(y,y)\le M$ and
$\mu(B_i)\le C_v(2R)^D$, we may take
\phantomsection\label{idx:tau}\[
 m_i\le2\tau_P(B_i)\le2M C_v(2R)^D=C_\tau R^D,
 \qquad C_\tau:=2^{D+1}M C_v .
\]
It follows that $k_i\le\theta C_\tau R^D$.

For each integer $l\ge0$ put
\[
 I_l=\{i:d_i>S+h',\quad lR\le d_i-S<(l+1)R\}.
\]
These sets partition the distant indices. Each $i\in I_l$ satisfies
$d_i<(u+l+1)R$. Since the centers are $R$-separated and $R\le rH$,
the packing estimate \eqref{e-c-pack} with $t=u+l+1$ gives
$\# I_l\le C_{\rm pack}(u+l+2)^D$.
The two defining inequalities for $I_l$ give separate bounds on
the two exponential factors. We obtain
\[
 e^{-2(d_i-S)/(\beta R)}
 =e^{-(d_i-S)/(\beta R)}e^{-(d_i-S)/(\beta R)}
 \le e^{-h'/(\beta R)} e^{-l/\beta}
 =e^{-\sqrt u/\beta}e^{-l/\beta}.
\]
The first factor records the distance across the buffer. The second
makes the sum over shells converge. Since $u\ge1$,
$u(l+3)-(u+l+2)=(u-1)(l+2)\ge0$, and $Ru=S$. Consequently
\begin{align*}
 \sum_{d_i>S+h'}\mathcal L_i(E)
 &=\sum_{l=0}^{\infty}\sum_{i\in I_l}\mathcal L_i(E)\\
 &\le \theta C_\tau C_{\rm pack}\left(1+\frac{C_3}{\beta}\right)^2
 R^D e^{-\sqrt u/\beta}
 \sum_{l=0}^{\infty}(u+l+2)^D e^{-l/\beta}\\
 &\le C_\beta S^D e^{-\sqrt u/\beta},
\end{align*}
\phantomsection\label{idx:cbeta}where we define
\[
C_\beta:=\theta C_\tau C_{\rm pack}
 \left(1+\frac{C_3}{\beta}\right)^2
 \sum_{l=0}^{\infty}(l+3)^D e^{-l/\beta}.
\]

\paragraph{The trace remaining at the next stage.}
Adding the two estimates gives
\[
 \tau_Q(E)\le\tfrac14\tau_P(E)
   +\big(C_{\rm near}u^{-1/2}+C_\beta e^{-\sqrt u/\beta}\big)S^D .
\]
By $e^t\ge t$ for $t>0$, we have $e^{-\sqrt u/\beta}\le\beta/\sqrt u$.
The choice of $A$ at the beginning of Section~\ref{layer} includes
\[
 A\ge\left(\frac{4\sqrt2(C_{\rm near}+\beta C_\beta)}a\right)^{2/3}.
\]
Since $u\ge A^{2j+3}/2$ and $A\ge4$, this implies
\begin{align*}
 C_{\rm near}u^{-1/2}+C_\beta e^{-\sqrt u/\beta}
 &\le(C_{\rm near}+\beta C_\beta)u^{-1/2}\\
 &\le\sqrt2(C_{\rm near}+\beta C_\beta)A^{-3/2}A^{-j}
 \le(a/4)2^{-j}.
\end{align*}
As $R_j/2\le R_{j+1}/2\le S\le rH$, the incoming trace bound \eqref{indtrace}
$\tau_P(E)\ge a2^{-j}S^D$ applies. Hence
$\tau_Q(E)\le\tfrac14\tau_P(E)+(a/4)2^{-j}S^D\le\tfrac12\tau_P(E)$.
Using $P_{j+1}=P-Q$ and linearity of the local trace, we obtain
\[
 \tau_{P_{j+1}}(E)=\tau_P(E)-\tau_Q(E)
 \ge\tfrac12\tau_P(E)\ge a2^{-j-1}S^D .
\]
This proves \eqref{indtrace} at the next stage.

\section{Assembling the full basis}\label{assembly}
\subsection{From projections to lists of sections}
Let $k_{ji}$ denote the number of columns chosen at center $i$
during stage $j$, and let $U_{ji}:\C^{k_{ji}}\to\acal_p$ denote
the corresponding isometry. The range of $U_{ji}$ is the subspace
contributed by that block at stage $j$. Iterating the orthogonal
decomposition gives
\begin{equation}
 \ran P_0=
 \left(\bigoplus_{0\le j<J_*}\ \bigoplus_i\ran U_{ji}\right)
            \oplus\ran P_{J_*}.
 \label{decomp}
\end{equation}
Indeed, at each step $P_j=P_{j+1}+\sum_i U_{ji}U_{ji}^*$ with
orthogonal ranges. Take the columns of every block, followed by
any orthonormal basis of the last range as a single final block,
which is omitted if the range is zero. This gives $N$ vectors.
For a block of length $k\ge1$, denote its columns by $u_0,\ldots,u_{k-1}$
and put $\sigma(x)=(\sum_b|u_b(x)|^2)^{1/2}$. This is exactly the
norm of its evaluation row. For an ordinary block, at each mesh point we have
$\sigma(x)^2\le P_j(x,x)\le M q^j$ because its range is contained
in $\ran P_j$. Combining this estimate with \eqref{block2} and using
$\min(a_1,a_2)\le\sqrt{a_1a_2}$ for nonnegative numbers gives
\begin{equation}
 \sigma(x)\le C q^{j/4}e^{-l/(2{\beta})}
 \quad\text{if } l R_j\le d(x,z_i)<(l+1)R_j,\quad x\in\Lambda .
 \label{row}
\end{equation}
For the final block $\sigma(x)\le\sqrt M q^{J_*/2}$ by
\eqref{inddiag}.

Let $b$ be the column number within a block $U_{ji}$, beginning at zero.
For a phase $z\in\C$ of modulus one, the triangle inequality gives only
\[
 \left|\sum_{b=0}^{k-1}z^b u_b(x)\right|
 \le\sum_{b=0}^{k-1}|u_b(x)|\le \sqrt{k}\,\sigma(x).
\]
Random signs yield cancellation for a fixed point and phase. To make a single choice work simultaneously for all points and phases,
we count mesh points by distance and use a finite grid of phases.
The estimate near the center grows at most linearly in $j$.

\begin{lemma}\label{lem-signs}
There exists a constant $C_{\rm sign}>0$, independent of $p$ and the layer index $j$, with the following property. In each ordinary block at scale $R=R_j$, one can choose signs
$\xi_b\in\{-1,1\}$ such that for every $x\in\Lambda$ in shell $l$
as in \eqref{row},
\begin{equation}
 \sup_{|z|=1}\left|\sum_{b=0}^{k-1}\xi_b z^b u_b(x)\right|
   \le C_{\rm sign}\sqrt{\log(2R)+\log(l+2)}\,\sigma(x).
 \label{signbound}
\end{equation}
For a nonempty final block, one can choose signs so that, for every
$x\in\Lambda$,
\[
 \sup_{|z|=1}\left|\sum_{b=0}^{k-1}\xi_b z^b u_b(x)\right|
 \le C_{\rm sign}\sqrt{\log(4R_{J_*})}\,\sigma(x).
\]
\end{lemma}
We prove the lemma in the remainder of this subsection.

Fix one nonempty block and let $(u_0,\ldots,u_{k-1})$ be the orthonormal basis. We choose its signs
once for all points and phases. For an ordinary block, write $R=R_j$
and put $\Lambda_l=\{x\in\Lambda:lR\le d(x,z_i)<(l+1)R\}$ for
integers $l\ge0$. The final block has no distinguished center.
We test the entire mesh at once. To use the same counting argument,
we set $R=R_{J_*}$, $\Lambda_0=\Lambda$ and
$\Lambda_l=\varnothing$ for $l\ge1$. Here the index $0$ labels the
single set of tests and imposes no distance condition.
In both cases, $R\ge1$. We first estimate the probability of
failure for a single point and phase, then bound the probability
that any of the required inequalities fails.

Give each of the $2^k$ points of $\Omega=\{-1,1\}^k$ probability
$2^{-k}$. For $\omega=(\omega_0,\ldots,\omega_{k-1})\in\Omega$,
put $\xi_b(\omega)=\omega_b$ for $0\le b<k$. These coordinate
functions are independent and take each sign with probability $1/2$.

\subsubsection*{A probability estimate for one point and one phase}
Fix $x\in\Lambda$ and $|z|=1$ before drawing the signs. Choose a
unit vector $\eta_x\in L_x^p$. The map $\C\to L_x^p$ sending
$\zeta$ to $\zeta\eta_x$ is a linear isometry onto the fiber.
Write $u_b(x)=\chi_b(x)\eta_x$ with $\chi_b(x)\in\C$ and put $a_b=z^b\chi_b(x)$.
Then
\[
 S=\sum_{b=0}^{k-1}\xi_b a_b,\qquad
 \sum_b \xi_b z^b u_b(x)=S\eta_x,\qquad
 \sum_b |a_b|^2=\sum_b|\chi_b(x)|^2=\sigma(x)^2 .
\]
All unqualified sums and products over $b$ run from $0$ to $k-1$.
If $\sigma(x)=0$, each $a_b=0$ and the sum vanishes for every
choice. Otherwise abbreviate $\sigma=\sigma(x)>0$ for this fixed point.

Take real numbers $r_b$ with $\sum_b r_b^2\le\sigma^2$.
We will use $r_b=\operatorname{Re}a_b$ and three related choices.
For $Y=\sum_b\xi_b r_b$ and any real $t>0$, expand the finite sum
over signs. Each factor depends on just one coordinate, so
\begin{align*}
 \Exp e^{tY}
 &=2^{-k}\sum_{\omega_0=\pm1}\cdots\sum_{\omega_{k-1}=\pm1}
                      \prod_b e^{t\omega_b r_b}\\
 &=\prod_b\frac{e^{tr_b}+e^{-tr_b}}2
 \le\exp((t^2/2)\sum_b r_b^2)\le e^{t^2\sigma^2/2}.
\end{align*}

For $v>0$, we have
\[
 \Prob(Y \ge v)
 \le\Exp e^{t(Y-v)}\le e^{t^2\sigma^2/2-tv}.
\]
Taking $t=v/\sigma^2>0$ gives $\Prob(Y\ge v)\le e^{-v^2/(2\sigma^2)}$.

Write $S=Y_1+\iu Y_2$, where $Y_1=\sum_b\xi_b\operatorname{Re}a_b$ and
$Y_2=\sum_b\xi_b\operatorname{Im}a_b$. Each of $Y_1,-Y_1,Y_2,-Y_2$
is a real sum of the type just considered, because each coefficient
has square at most $|a_b|^2$.

For $w>0$ set $v=w\sigma/\sqrt2$. If $|Y_1|\le v$ and $|Y_2|\le v$,
then $|S|^2=Y_1^2+Y_2^2\le2v^2=w^2\sigma^2$. Thus
\[
 \{|S|>w\sigma\}\subseteq
 \{Y_1>v\}\cup\{-Y_1>v\}\cup\{Y_2>v\}\cup\{-Y_2>v\}.
\]
The probability of each event on the right-hand side is at most
\[
 e^{-v^2/(2\sigma^2)}
 =\exp\left(-\frac{w^2\sigma^2/2}{2\sigma^2}\right)=e^{-w^2/4}.
\]
Therefore,
\begin{equation}
\Prob\left(\left|\sum_b\xi_b a_b\right|>w\sigma(x)\right)
 \le4e^{-w^2/4}.
 \label{prob}
\end{equation}
When $\sigma(x)=0$ the strict event is empty. Equation \eqref{prob}
controls one fixed pair $(x,z)$. The next step reduces the entire
circle of phases to a finite list of tests.

\subsubsection*{Reducing the circle to a finite grid}
Fix any outcome of the signs and any point $x$. We now give a
deterministic estimate valid for every such choice. In the unit
frame at $x$, define the scalar function
\[
 F:\R\to\C,\qquad F(t)=\sum_b\xi_b \chi_b(x) e^{\iu bt},
 \qquad M_F=\max_{0\le t\le2\pi}|F(t)|.
\]
The finite sum is smooth and $2\pi$-periodic,
so its maximum modulus exists on the compact interval. Every phase
is $z=e^{\iu t}$ for some $t$ in this interval. Hence $M_F$
equals the supremum in \eqref{signbound} for these signs and this $x$.

Since $\xi_b \chi_b(x)=\frac1{2\pi}\int_0^{2\pi} F(t)e^{-\iu bt}\,dt,$ we have
\[
|\chi_b(x)|\le\frac1{2\pi}\int_0^{2\pi}|F(t)|\,dt\le M_F .
\]
Also,
\[
 |F'(t)|=\left|\sum_b\iu b\,\xi_b \chi_b(x) e^{\iu bt}\right|
 \le\sum_b b|\chi_b(x)|\le M_F\sum_{b=0}^{k-1}b=\frac{k(k-1)}2 M_F .
\]

Let $\varsigma =\lceil4\pi(k+1)^2\rceil$, with the ceiling rounding up.
Use the angles $t_a=2\pi a/\varsigma$, $0\le a<\varsigma$, and phases
$\zeta_a=e^{\iu t_a}$. Adjacent angles are $2\pi/\varsigma$ apart,
including the last gap back to zero. A maximizing angle $t_*$ is
within $\pi/\varsigma$ of some $t_a$ modulo $2\pi$. Replace $t_a$ by a
translate $t_a'=t_a+2\pi h$, $h$ an integer, so
$|t_*-t_a'|\le\pi/\varsigma$. Periodicity and integration of $F'$ give
\begin{align*}
 M_F-|F(t_a)|
 &\le |F(t_*)-F(t_a')|
 \le |t_*-t_a'|\sup_t|F'(t)|\\
 &\le \frac{\pi}{\varsigma}\frac{k(k-1)}2 M_F
 \le\frac{k(k-1)}{8(k+1)^2}M_F\le\frac18 M_F .
\end{align*}
Thus the grid maximum is at least $7M_F/8$, so in particular
\[
 M_F\le2\max_{0\le a<\varsigma}|F(t_a)|.
\]
This also covers $M_F=0$ and $k=1$, when the derivative vanishes.
The grid depends only on $k$ and is fixed before any sign is drawn.

\subsubsection*{Counting mesh points and columns}
We now fix constants $C_5,C_6\ge1$, independent of $p,j,i,l$, such that
\[
 k\le C_5 R^D,\qquad \#\Lambda_l\le C_6 R^D(l+2)^D.
\]
For an ordinary block, $k=k_{ji}\le m_i$ by construction.
For the final block, $k\le N$ and $H<R_{J_*}/r=R/r$ by the
stopping rule. \phantomsection\label{idx:five}By \eqref{upperm}
and \eqref{rank} we may take
\[
 C_5=\max\{1,C_\tau,M\nu(X)r^{-D}\}.
\]
Indeed, $m_i\le C_\tau R^D$ for an ordinary block, while
$N\le M\nu(X)H^D\le M\nu(X)r^{-D}R^D$ for the final block.

For the mesh bound, recall that $\Lambda$ in Lemma~\ref{lem-mesh}
is $h_0$-separated for a fixed $0<h_0\le r\le rH$. For an ordinary
block the shell lies in $B(z_i,(l+1)R)$. Apply \eqref{e-c-pack}
with $\varrho=h_0$ and $t=(l+1)R/h_0$. Since $R\ge1$ and $l\ge0$,
\begin{align*}
 \#\Lambda_l
 &\le N_{h_0}\bigl(z_i,(l+1)R/h_0\bigr)
 \le C_{\rm pack}\bigl(1+(l+1)R/h_0\bigr)^D\\
 &\le C_{\rm pack}(1+h_0^{-1})^D R^D(l+2)^D .
\end{align*}
For the final block, the open balls $B(x,h_0/3)$, $x\in\Lambda$,
are disjoint because $2h_0/3<h_0$. Each has measure at least
$c_v(h_0/3)^D$ by the lower volume bound in Section~\ref{scaled-volumes}.
Since $H<R/r$,
\[
 \#\Lambda_0\,c_v(h_0/3)^D
 \le\sum_{x\in\Lambda}\mu(B(x,h_0/3))
 \le\mu(X)=H^D\nu(X)\le r^{-D}R^D\nu(X).
\]
The other shells are empty. We can therefore take
\phantomsection\label{idx:six}\[
 C_6=\max\left\{1,\ C_{\rm pack}(1+h_0^{-1})^D,\
             \frac{3^D\nu(X)}{c_v r^D h_0^D}\right\}.
\]

\phantomsection\label{idx:seven}Since $1\le k\le C_5R^D$, we have $k+1\le2k$ and $R^{2D}\ge1$.
Consequently
\[
 \varsigma\le4\pi(k+1)^2+1\le16\pi C_5^2R^{2D}+1
 \le C_7 R^{2D},\qquad C_7:=16\pi C_5^2+1 .
\]
Each mesh point is tested at all $\varsigma$ phases. The number of tests
in shell $l$ is therefore at most
\[
\varsigma\,\#\Lambda_l\le
 C_7 R^{2D}\cdot C_6 R^D(l+2)^D
 =C_7 C_6 R^{3D}(l+2)^D.
\]

\subsubsection*{Bounding the probability of failure}
For a constant $C_8>0$ to be fixed below, set
\[
 w_l=C_8\sqrt{\log(2R)+\log(l+2)},\qquad \gamma=C_8^2/4 .
\]
Since $R\ge1$ and $l\ge0$, each $w_l$ is positive. For
$x\in\Lambda_l$ and $0\le a<\varsigma$ define the event
\[
 E_{x,a}=\left\{\omega\in\Omega:
 \left|\sum_b\xi_b(\omega)\zeta_a^b u_b(x)\right|>w_l\sigma(x)\right\}.
\]
By \eqref{prob} the probability of that event is bounded by
\begin{align*}
 \Prob(E_{x,a})
 &\le4e^{-w_l^2/4}
 =4\exp\big(-\gamma[\log(2R)+\log(l+2)]\big)\\
 &=4(2R)^{-\gamma}(l+2)^{-\gamma}.
\end{align*}

Let $E=\bigcup_{l\ge0}\bigcup_{x\in\Lambda_l}\bigcup_{a=0}^{\varsigma-1}E_{x,a}$.
Only finitely many shells are occupied because $\Lambda$ is finite.
The events may be strongly dependent because they involve the same signs.
Applying the union bound to this finite family gives
\begin{align*}
 \Prob(E)
&\le\sum_{l\ge0}\sum_{x\in\Lambda_l}\sum_{a=0}^{\varsigma-1}\Prob(E_{x,a})\\
 &\le\sum_{l\ge0}\varsigma\,\#\Lambda_l\cdot4(2R)^{-\gamma}(l+2)^{-\gamma}\\
 &\le4C_7 C_6 R^{3D}(2R)^{-\gamma}
                  \sum_{l=0}^\infty(l+2)^{D-\gamma}=4C_7 C_6\,2^{-\gamma}R^{3D-\gamma}
                  \sum_{l=0}^\infty(l+2)^{D-\gamma}.
\end{align*}
Here we have extended the sum of nonnegative bounds to all shells.

Require $\gamma\ge3D+2$. Then $3D-\gamma\le-2$, so
$R^{3D-\gamma}\le1$. Also $D-\gamma\le-2D-2\le-2$, and
\[
 \sum_{l=0}^\infty(l+2)^{D-\gamma}
 \le\sum_{l=0}^\infty\frac1{(l+2)^2}
 \le\sum_{l=0}^\infty\left(\frac1{l+1}-\frac1{l+2}\right)=1.
\]
Indeed, the difference equals $1/((l+1)(l+2))$, and the partial
sum through $l=s$ is $1-1/(s+2)$. Thus
$\Prob(E)\le4C_7 C_6\,2^{-\gamma}$.

Put $\log_2 y=\log y/\log 2$ for $y>0$. Take
\phantomsection\label{idx:eight}\[
 \displaystyle
 \gamma=\max\{3D+2,\log_2(8C_7 C_6)\},
 \qquad C_8=2\sqrt{\gamma}.
\]
This gives $\gamma=C_8^2/4$ as required. Since
$2^\gamma\ge8C_7 C_6$, the preceding estimate becomes
\[
 \Prob(E)\le4C_7 C_6\,2^{-\gamma}
 \le\frac{4C_7 C_6}{8C_7 C_6}=\frac12 .
\]
Hence $\Prob(E^c)\ge1/2$. Thus at least $2^{k-1}$ sign patterns pass every grid test. Choose $\{\xi_b\}_{0\leq b\leq k-1}$ to be any one of them and fix this choice.

\subsubsection*{Extending the estimate from the grid to all phases}
For any $l\ge0$ and $x\in\Lambda_l$, the chosen outcome belongs
to none of the events $E_{x,a}$. By the definition of $F$,
\[
 |F(t_a)|=\left|\sum_b\xi_b \zeta_a^b u_b(x)\right|
 \le w_l\sigma(x)\qquad(0\le a<\varsigma).
\]
The deterministic estimate of $M_F$ by twice the maximum on the
grid applies to every sign pattern. For the chosen pattern it gives
\begin{align*}
 \sup_{|z|=1}\left|\sum_b\xi_b z^b u_b(x)\right|
 &\le2\max_{0\le a<\varsigma}|F(t_a)|\le2w_l\sigma(x)\\
 &=4\sqrt{\gamma}\,\sqrt{\log(2R)+\log(l+2)}\,\sigma(x).
\end{align*}
\phantomsection\label{idx:sign}This proves \eqref{signbound} with $C_{\rm sign}:=4\sqrt{\gamma}$. For the final block, $\Lambda_0=\Lambda$, so the estimate with
$l=0$ applies to every $x\in\Lambda$. Its logarithmic factor is
$\sqrt{\log(2R_{J_*})+\log 2}=\sqrt{\log(4R_{J_*})}$.
All constants were
chosen using only $D,C_5,C_6$, so the same $C_{\rm sign}$ works for every
block, independently of $p$, the center, the stage and the scale.

\subsubsection*{Choosing signs independently for each block}
For each block, its inequalities involve only the signs attached
to that block. Choose one successful list for the first block, keep
it fixed, and repeat for every other block. Changing the signs in
one block leaves every other block sum unchanged. Since there are
finitely many blocks for each $p$, these choices give simultaneous
validity of \eqref{signbound} on all blocks. This completes the proof of the lemma.

\subsection{Proof of the main theorem}
We now sum the estimates over all blocks. The normalization factor $1/\sqrt N$ in the
Fourier transform across all $N$ columns offsets the change of scale
when we return to the original volume form.
\begin{proof}[Proof of Theorem~\ref{thm:main}]
Order the basis in \eqref{decomp} with the vectors of each block
consecutive. Call the resulting vectors $v_a$, $0\le a<N$, and
attach the signs $\xi_a$ of Lemma~\ref{lem-signs}. For $x\in\Lambda$
and $|z|=1$, a block starting at index $a_0$ contributes $z^{a_0}$
times its local polynomial. This factor has modulus one.
In a fixed layer $j$, the number of centers in shell $l$ around
$x$ is at most $C_{\rm pack}(l+2)^D$ by \eqref{e-c-pack}. Thus, by the triangle inequality, the contribution of this layer
has modulus at most
\begin{align*}
 &C q^{j/4}\sum_{l\ge0}(l+2)^D e^{-l/(2{\beta})}
             \sqrt{\log(2R_j)+\log(l+2)}\\
 &\hspace{2em}\le C' q^{j/4}\sqrt{\log(2R_j)}
 \le C''(j+1)q^{j/4}.
\end{align*}
For the first inequality, use $\sqrt{a+b}\le\sqrt a+\sqrt b$,
$\log(2R_j)\ge\log2$ and convergence of the two exponentially
weighted series. The second follows from
$\log(2R_j)=\log2+(j+1)^2\log A$.

For the final block, set
\[
 \phantomsection\label{idx:final} C_A:=C_{\rm sign}\sqrt{M\log(4A)}=4\sqrt{\gamma M\log(4A)}.
\]
Here $\gamma$ is fixed in the proof of Lemma~\ref{lem-signs}, $M$ is
the diagonal bound in \eqref{e-berg}, and $A$ is the base of the radii.
Thus $C_A$ is independent of $p$ and the stopping index $J_*$.
If the final block is nonempty, the last assertion of
Lemma~\ref{lem-signs} applies directly to every $x\in\Lambda$.
Since $\sigma(x)\le\sqrt M\,q^{J_*/2}$ by \eqref{inddiag}, the
modulus of its contribution is at most
\begin{align*}
 C_{\rm sign}\sqrt{\log(4R_{J_*})}\,\sigma(x)
 &\le 4\sqrt{\gamma M}\,\sqrt{\log(4R_{J_*})}\,q^{J_*/2}\\
 &\le C_A(J_*+1)q^{J_*/2}.
\end{align*}
The last inequality follows from $R_{J_*}=A^{(J_*+1)^2}$ and
\[
 \log(4R_{J_*})=\log 4+(J_*+1)^2\log A
 \le (J_*+1)^2\log(4A),
\]
since $(J_*+1)^2\ge1$. If the final block is empty, its contribution
is zero and the bound still holds.

Since
$\sum_{j\ge0}(j+1)q^{j/4}=(1-q^{1/4})^{-2}<\infty$
by the geometric series, and $q^{J_*/2}\le q^{J_*/4}$,
we obtain
\[
  \sup_{x\in\Lambda,\ |z|=1}
          \left|\sum_{a=0}^{N-1}\xi_a z^a v_a(x)\right|\le C .
\]
The same estimate holds when $J_*=0$. For each integer satisfying $0\le l<N$, let $z_l=e^{2\pi\iu l/N}$ and define
\[
 t_l=N^{-1/2}\sum_{a=0}^{N-1}\xi_a e^{2\pi\iu  al/N}v_a.
\]
The entry of the Gram matrix corresponding to rows $l,l'$ is
$N^{-1}\sum_{a=0}^{N-1}\zeta^a$ with
$\zeta=e^{2\pi\iu (l-l')/N}$, using linearity in the first argument, since $|\xi_a|=1$. When $l=l'$ the sum
is $N$. Otherwise $\zeta\ne1$, $\zeta^N=1$, so the sum equals
$(1-\zeta^N)/(1-\zeta)=0$. Thus the $N$ vectors are orthonormal
and span the $N$-dimensional space. At $z=z_l$, the signed sum we have just bounded equals $\sqrt N\,t_l(x)$.
Thus the supremum norms of the transformed sections on the mesh are at most
$C/\sqrt N$ and \eqref{mesh} gives $\|t_l\|_\infty\le 2C/\sqrt N$.

Finally, $s_{p,l+1}=H^{D/2}t_l$ satisfies
\[
 \int_X h^p(s_{p,l+1},s_{p,l'+1})\,d\nu
 =\int_X h^p(t_l,t_{l'})\,d\mu=\delta_{ll'},
\]
and
\[
 \|s_{p,l+1}\|_\infty\le 2C\sqrt{H^D/N}\le \frac{2C}{\sqrt{c_0\nu(X)}}
\]
by \eqref{rank}. Here $\delta_{ll'}$ equals one for $l=l'$ and
zero otherwise. All large-$p$ thresholds are fixed. In the finitely
many remaining spaces, choose arbitrary orthonormal bases. By compactness and
continuity, the finitely many resulting sections have a common supremum bound. Taking
the larger of that bound and the preceding one completes the proof.
\end{proof}

\bibliographystyle{plain}

\bibliography{references}

\begin{thebibliography}{10}

\bibitem{Bourgain1985Ball}
Jean Bourgain.
\newblock Applications of the spaces of homogeneous polynomials to some problems on the ball algebra.
\newblock {\em Proceedings of the American Mathematical Society}, 93(2):277--283, 1985.

\bibitem{Bourgain2016Bases}
Jean Bourgain.
\newblock On uniformly bounded bases in spaces of holomorphic functions.
\newblock {\em American Journal of Mathematics}, 138(2):571--584, 2016.

\bibitem{DaiRan2026Real}
Feng Dai and Jiashu Ran.
\newblock Uniformly bounded real orthonormal bases of spherical harmonics and spherical polynomials.
\newblock arXiv:2612.12442, 2026.

\bibitem{GFR2026Sphere}
Felipe Gon{\c c}alves, Jo{\~a}o~P. Ferreira, and Maksym Radziwi{\l}{\l}.
\newblock Uniformly bounded orthonormal bases of homogeneous polynomials on the complex sphere.
\newblock arXiv:2610.14160, 2026.

\bibitem{HeWangZhangZhu2026Real}
Miao He, Penghui Wang, Fan Zhang, and Zeyou Zhu.
\newblock Uniformly bounded real spherical harmonic bases in dimensions three and higher.
\newblock arXiv:2611.41316, 2026.

\bibitem{ma2015exponential}
Xiaonan Ma and George Marinescu.
\newblock {Exponential estimate for the asymptotics of Bergman kernels}.
\newblock {\em Mathematische Annalen}, 362(3):1327--1347, 2015.

\bibitem{MarzoOrtega2015Sphere}
Jordi Marzo and Joaquim Ortega-Cerd{\`a}.
\newblock Uniformly bounded orthonormal polynomials on the sphere.
\newblock {\em Bulletin of the London Mathematical Society}, 47(5):883--891, 2015.

\bibitem{Rudin1986Ball}
Walter Rudin.
\newblock {\em New Constructions of Functions Holomorphic in the Unit Ball of {$\mathbb{C}^n$}}.
\newblock Number~63 in CBMS Regional Conference Series in Mathematics. American Mathematical Society, Providence, RI, 1986.

\bibitem{RyllWojtaszczyk1983}
J.~Ryll and P.~Wojtaszczyk.
\newblock On homogeneous polynomials on a complex ball.
\newblock {\em Transactions of the American Mathematical Society}, 276(1):107--116, 1983.

\bibitem{Shiffman2015Sections}
Bernard Shiffman.
\newblock Uniformly bounded orthonormal sections of positive line bundles on complex manifolds.
\newblock In {\em Analysis, Complex Geometry, and Mathematical Physics: In Honor of {Duong H. Phong}}, volume 644 of {\em Contemporary Mathematics}, pages 227--240. American Mathematical Society, Providence, RI, 2015.

\bibitem{sz1}
Bernard Shiffman and Steve Zelditch.
\newblock {Distribution of zeros of random and quantum chaotic sections of positive line bundles}.
\newblock {\em Comm. Math. Phys.}, 200(3):661--683, 1999.

\bibitem{WZZ2026Rudin}
Penghui Wang, Fan Zhang, and Zeyou Zhu.
\newblock {Rudin's} problem on uniformly bounded homogeneous orthonormal bases.
\newblock arXiv:2610.29946, 2026.

\bibitem{Zelditch2000Szego}
Steve Zelditch.
\newblock {Szeg{\"o} kernels and a theorem of Tian}.
\newblock {\em Internat. Math. Res. Notices}, 1998(6):317--331, 1998.

\end{thebibliography}

\end{document}